\documentclass[11pt,reqno]{amsart}
\usepackage[T1]{fontenc}
\usepackage[utf8]{inputenc}
\usepackage{lmodern}
\usepackage{amsmath,amssymb,amsthm,mathtools}
\usepackage[margin=1.15in]{geometry}
\usepackage{microtype}
\usepackage{enumitem}
\usepackage{xcolor}
\usepackage{tikz}
\usetikzlibrary{arrows.meta,positioning,calc,angles,quotes}
\usepackage[colorlinks=true,linkcolor=blue,citecolor=blue,urlcolor=blue]{hyperref}

\numberwithin{equation}{section}
\newtheorem{theorem}{Theorem}[section]
\newtheorem{proposition}[theorem]{Proposition}
\newtheorem{lemma}[theorem]{Lemma}
\newtheorem{corollary}[theorem]{Corollary}
\theoremstyle{definition}
\newtheorem{definition}[theorem]{Definition}
\theoremstyle{remark}

\newcommand{\R}{\mathbb{R}}
\newcommand{\T}{\mathcal{T}}
\newcommand{\dd}{\,\mathrm{d}}
\newcommand{\norm}[1]{\lVert #1\rVert}

\newcommand{\diver}{\operatorname{div}}
\newcommand{\tr}{\operatorname{tr}}
\newcommand{\Id}{\operatorname{Id}}
\newcommand{\dist}{\operatorname{dist}}

\newcommand{\Qx}{\mathcal{Q}_x}
\newcommand{\Qy}{\mathcal{Q}_y}
\newcommand{\Qg}{\mathcal{Q}_\Gamma}
\newcommand{\Qxs}{\mathcal{Q}_x^*}
\newcommand{\Qys}{\mathcal{Q}_y^*}
\newcommand{\Qxys}{\mathcal{Q}_{xy}^*}
\newcommand{\Qgs}{\mathcal{Q}_\Gamma^*}

\title[Polygonal Saint--Venant inequality]{The polygonal Saint--Venant inequality for Robin torsional rigidity}

\author{Yijing Chen}
\address{School of Mathematics and Statistics, HNP-LAMA, Central South University, Changsha, Hunan 410083, P. R. China}
\email{chenyijingpde@qq.com}

\author{Zhuo Cheng}
\address{School of Mathematics and Statistics, HNP-LAMA, Central South University, Changsha, Hunan 410083, P. R. China}
\email{zhuo@outlook.cz}

\author{Hang Yang}
\address{School of Mathematics, Hunan University, Changsha, P. R. China}
\email{hangyang0925@gmail.com}


\begin{document}

\begin{abstract}
Let $n\geq3$ be an integer, $A>0$ and $\beta>0$. Every simple polygon $\Omega\subset\R^2$ with at most $n$ sides and area $A$ satisfies $\T_\beta(\Omega)\leq\T_\beta(P_{n,A})$, where $\T_\beta$ is the torsional rigidity with Robin boundary conditions and $P_{n,A}$ is the regular $n$-gon of area $A$; equality holds if and only if $\Omega$ is congruent to $P_{n,A}$. This is the Robin analogue of the polygonal Saint--Venant inequality proved in the Dirichlet case by Bogosel, Bucur and Fragal\`a. Since dilations rescale the Robin parameter, their argument does not apply at fixed $\beta$. We establish a sharp comparison between convex polygonal caps and isosceles triangles of equal area and apex angle. We further prove that the mixed torsional rigidity of isosceles triangles is strictly concave in the apex angle when the area is proportional to that angle.\end{abstract}

\maketitle

\section{Introduction}\label{sec:intro}

Let $\Omega\subset\R^2$ be a bounded Lipschitz domain and let $\beta>0$. The Robin torsion function of $\Omega$ is the unique weak solution $u=u_{\Omega,\beta}\in H^1(\Omega)$ of
\begin{equation}\label{eq:robin}
 -\Delta u=1\quad\text{in }\Omega,\qquad
 \partial_\nu u+\beta u=0\quad\text{on }\partial\Omega,
\end{equation}
where $\nu$ is the exterior unit normal, and the torsional rigidity of $\Omega$ is
\begin{equation}\label{eq:Tdef}
 \T_\beta(\Omega)=\int_\Omega u_{\Omega,\beta}\dd x
 =\max_{v\in H^1(\Omega)}\left\{2\int_\Omega v\dd x-\int_\Omega|\nabla v|^2\dd x-\beta\int_{\partial\Omega}v^2\dd s\right\}.
\end{equation}

Problem~\eqref{eq:robin} describes steady unidirectional flow of a viscous fluid through a channel with Navier slip at the walls: in the normalization of \cite[Sections~1.2--1.3]{KW} and \cite{KeadySlip}, $\T_\beta(\Omega)$ is proportional to the flow rate and $\beta^{-1}$ is the slip length. Robin problems with constant right-hand side were studied earlier in \cite{KM}. For fixed $\Omega$ one has $\T_\beta(\Omega)\to\T_\infty(\Omega)$ as $\beta\to\infty$, where $\T_\infty$ is the Dirichlet torsional rigidity, and, for connected $\Omega$, $\beta\T_\beta(\Omega)\to|\Omega|^2/|\partial\Omega|$ as $\beta\downarrow0$; see \cite[Sections~6.1--6.2]{GHLY} and \cite{BO}.

The Robin Saint--Venant inequality 
\[\T_\beta(\Omega)\leq\T_\beta(B)\] 
for the disk $B$ of equal area was firstly proved by Bucur and Giacomini \cite[Theorem~1.1]{BGSV}. Alvino, Nitsch and Trombetti \cite[Theorems~1.1 and~1.3]{ANT} obtained Talenti-type comparisons, including a pointwise comparison in the planar torsion case. The rigidity of the planar Robin Talenti comparison
was established in \cite[Theorem~1]{MP}.
The quantitative Robin Saint--Venant inequality was
proved in \cite[Theorem~2]{BGN}, while quantitative
Talenti-type estimates were obtained in
\cite[Theorems~1.2--1.4]{ABCMP}.

The corresponding optimization problems for polygons
date back to P\'olya and Szeg\H{o}~\cite[p.~158]{PS},
who conjectured in 1951 that, among $n$-gons of
prescribed area $A$, the regular $n$-gon $P_{n,A}$
maximizes the Dirichlet torsional rigidity $\T_\infty$
and minimizes the first Dirichlet eigenvalue.
The cases $n=3$ and $n=4$ were established by Steiner
symmetrization. For $n\geq5$, however, this argument
does not extend directly, since Steiner symmetrization
may increase the number of sides
\cite[Section~1]{BBFlocal}.
Both conjectures remained open in their full generality
for nearly 75 years.
Partial results on the polygonal Saint--Venant
inequality were obtained by Fragal\`a, Gazzola and
Lamboley~\cite[Corollary~4]{FGL} for convex polygons
satisfying a perimeter-asymmetry condition.
Further estimates for the torsional rigidity of
tangential polygons and numerical investigations of
the conjecture can be found in \cite{Keady} and
\cite{DL}, respectively.
For the polygonal Faber--Krahn conjecture,
Bogosel and Bucur~\cite{BB} reduced its proof for each
fixed $n\geq5$ to finitely many certified numerical
computations.

Substantial progress on both conjectures was made
in 2026.
Gui, Hu, Li and Zhang~\cite[Theorem~1.5]{GHLZ}
established the strict monotonicity of the torsional
rigidity of equal-area regular polygons with respect
to the number of sides, and Gui, Hu and
Li~\cite[Theorem~1.1]{GHL} proved a quantitative
Saint--Venant inequality for tangential polygons.
Bogosel~\cite[Theorem~1.1]{BogoselLocal} established
the strict local maximality of regular $n$-gons
for $5\leq n\leq25$ by a computer-assisted proof,
while Bogosel, Bucur and
Fragal\`a~\cite[Theorem~1]{BBFlocal} established
the corresponding result for all $n\geq5$ among
convex polygons by an analytic argument.
Meanwhile, Cheng, Gui, Hu and Li~\cite{CGHL}
proved the polygonal Faber--Krahn inequality for
convex polygons with sufficiently many sides.
Full proofs of both conjectures were obtained
in November 2026.
Wang~\cite{Wang} established both inequalities
within a unified framework of Dirichlet Sobolev
quotients, together with quantitative stability
estimates.
Bogosel, Bucur and Fragal\`a~\cite[Theorem~1]{BBF}
and Li~\cite{YLi} gave proofs of the polygonal
Saint--Venant and Faber--Krahn inequalities,
respectively.

In the Robin setting, Gui, Hu, Li and Yang \cite[Theorem~1.1 and Corollary~1.3]{GHLY} extended the quantitative Saint--Venant inequality of \cite{GHL} for tangential polygons to every $\beta>0$, which settles the triangle case, and proved strict monotonicity of the Robin torsional rigidity of equal-area regular polygons in the number of sides \cite[Theorem~1.4]{GHLY}. The polygonal optimization problem with Robin conditions was also studied in \cite[Appendices~A.1.2 and~A.2]{KW} and in \cite{KeadySlip}.

In this paper we prove the Robin analogue for every $\beta>0$. By a \emph{simple polygon} we mean a bounded domain whose boundary is a simple closed polygonal curve, and its \emph{sides} are the maximal straight segments of the boundary; a simple polygon need not be convex. Our main result is the following.

\begin{theorem}[Polygonal Saint--Venant inequality]\label{thm:main}
Let $n\geq 3$ be an integer, and fix $A>0$ and $\beta>0$. Every simple polygon $\Omega\subset\R^2$ with at most $n$ sides and area $|\Omega|=A$ satisfies
\begin{equation}\label{eq:main}
 \T_\beta(\Omega)\leq \T_\beta(P_{n,A}),
\end{equation}
where $P_{n,A}$ denotes the regular $n$-gon of area $A$. Equality holds in~\eqref{eq:main} if and only if $\Omega$ is congruent to $P_{n,A}$.
\end{theorem}

\subsection{Strategy of the proof}\label{subsec:architecture}

We use mixed boundary conditions. For a bounded
connected Lipschitz domain $Q\subset\R^2$ and a measurable
subset $\Gamma\subseteq\partial Q$ with
$\mathcal{H}^1(\Gamma)>0$, let $\T_\beta(Q,\Gamma)$ denote
the torsional rigidity of $Q$ with the Robin condition
on $\Gamma$ and homogeneous Neumann conditions on
$\partial Q\setminus\Gamma$.
Its variational characterization is given in
Section~\ref{sec:prelim}.
For $S>0$ and $\theta\in(0,\pi)$, let $I_{\theta,S}$
be the isosceles triangle of area $S$ and apex angle
$\theta$, and let $\Gamma_{\theta,S}$ denote its base.
We set
\begin{equation}\label{eq:introHF}
 H_\beta(S,\theta)
 =\T_\beta(I_{\theta,S},\Gamma_{\theta,S}),\qquad
 F_{\beta,A}(\theta)
 =H_\beta\!\left(\frac{A\theta}{2\pi},\theta\right).
\end{equation}

The proof rests on a decomposition of $\Omega$ due to Bogosel, Bucur and Fragal\`a \cite[Theorem~5 and Section~6]{BBF}. There are $3\leq k\leq n$ regions $U_1,\dots,U_k$ with $|U_j|=A\theta_j/(2\pi)$, where $\theta_j\in(0,\pi)$ and $\sum_{j=1}^k\theta_j=2\pi$, such that every connected component $V_{j,i}$ of $U_j$ is a convex polygonal cap in a triangle of apex angle $\theta_j$, with common base $F_{j,i}\subset\partial\Omega$ (Proposition~\ref{prop:partition}). Replacing the boundary conditions on $\partial V_{j,i}\setminus F_{j,i}$ by homogeneous Neumann conditions and summing over the components gives
\begin{equation}\label{eq:intro_relax}
 \T_\beta(\Omega)\leq\sum_{j=1}^k\sum_{i=1}^{r_j}\T_\beta(V_{j,i},F_{j,i}),
\end{equation}
where $r_j$ is the number of connected components of $U_j$.

The Dirichlet proof relies on the homogeneity $\T_\infty(\lambda Q)=\lambda^4\T_\infty(Q)$. At fixed $\beta$ the analogous identities are
\begin{equation}\label{eq:scaleintro}
 \T_\beta(\lambda Q,\lambda\Gamma)=\lambda^4\T_{\lambda\beta}(Q,\Gamma),\qquad
 \T_\beta(\lambda Q,\lambda\Gamma)\geq\lambda^3\T_\beta(Q,\Gamma)\quad(\lambda\geq1)
\end{equation}
(Lemma~\ref{lem:scale}). The Robin parameter therefore changes with the scale, and the argument has to be made at fixed $\beta$. Two estimates are needed.

\begin{enumerate}[label=\textup{(\roman*)},leftmargin=2.2em]
\item \emph{Comparison with isosceles triangles}
(Theorems~\ref{thm:triangle} and~\ref{thm:cap}):
every triangle $T$ of area $S$ with apex angle $\theta$
and opposite base $\Gamma$ satisfies
\[
 \T_\beta(T,\Gamma)\leq H_\beta(S,\theta),
\]
with equality if and only if $T$ is isosceles with apex
angle $\theta$. More generally, every convex polygonal
cap $Q$ of area $S$ in a triangle of apex angle $\theta$,
with common base $\Gamma$ (see Definition~\ref{def:cap}),
satisfies
\[
 \T_\beta(Q,\Gamma)\leq H_\beta(S,\theta).
\]
The triangle case is proved in Section~\ref{sec:triangles};
Section~\ref{sec:caps} reduces the general case to it
and excludes nontriangular maximizers by a second
variation with the base fixed.
\item \emph{Concavity in the apex angle} (Theorem~\ref{thm:concavity}):
\[
 F_{\beta,A}''(\theta)<0\quad\text{on }(0,\pi),\qquad F_{\beta,A}(0)=0,
\]
where the value at zero is understood by continuity. The proof follows the Robin parameter through the rescaling~\eqref{eq:scaleintro} and reduces $F_{\beta,A}$ to a variational problem on a fixed right triangle (Section~\ref{sec:angular}).
\end{enumerate}

By (i) and Corollary~\ref{cor:angle}, the inner sum in~\eqref{eq:intro_relax} is at most $H_\beta(|U_j|,\theta_j)=F_{\beta,A}(\theta_j)$ for every $j$. Summing over $j$ and applying concavity gives
\[
 \T_\beta(\Omega)\leq\sum_{j=1}^k F_{\beta,A}(\theta_j)
 \leq kF_{\beta,A}\!\left(\frac{2\pi}{k}\right)
 \leq nF_{\beta,A}\!\left(\frac{2\pi}{n}\right)=\T_\beta(P_{n,A}),
\]
where Jensen's inequality gives the second estimate and the strict decrease of $F_{\beta,A}(\theta)/\theta$ gives the third. The last equality follows by reflection symmetry of $P_{n,A}$, and the equality case from the strictness of these steps and the geometry of the partition. Section~\ref{sec:global} completes the proof.

\section{Mixed Robin--Neumann problems}\label{sec:prelim}

Let $Q\subset\R^2$ be a bounded connected Lipschitz
domain, let $\Gamma\subseteq\partial Q$ be a measurable
subset with $\mathcal{H}^1(\Gamma)>0$, and let $\beta>0$.
For measurable subsets of the boundary, $|\cdot|$ denotes one-dimensional Hausdorff measure.
We define the bilinear form
\begin{equation}\label{eq:B}
 B_{Q,\Gamma}(v,w)
 =\int_Q\nabla v\cdot\nabla w\dd x
 +\beta\int_\Gamma vw\dd s,
 \qquad v,w\in H^1(Q),
\end{equation}
where the boundary integral is understood in the sense
of traces. We write $B(v,w)$ for $B_{Q,\Gamma}(v,w)$
when $(Q,\Gamma)$ is fixed.

A weak solution of the mixed Robin--Neumann problem
\begin{equation}\label{eq:mixed}
 -\Delta u=1\quad\text{in }Q,\qquad
 \partial_\nu u+\beta u=0\quad\text{on }\Gamma,\qquad
 \partial_\nu u=0\quad\text{on }\partial Q\setminus\Gamma
\end{equation}
is a function $u\in H^1(Q)$ satisfying
\begin{equation}\label{eq:weak}
 B_{Q,\Gamma}(u,\varphi)
 =\int_Q\varphi\dd x
 \qquad\text{for all }\varphi\in H^1(Q).
\end{equation}
The boundary conditions in~\eqref{eq:mixed} are
understood in this weak sense.
The energy formulation of the Robin torsion problem
is standard; see \cite{vBB} and \cite[formula~(4)]{BGSV}.

\begin{proposition}\label{prop:wellposed}
Let $(Q,\Gamma)$ be as above and $\beta>0$. There is a constant $C_{Q,\Gamma}>0$ such that
\begin{equation}\label{eq:poincare}
 \norm{v}_{L^2(Q)}^2\leq C_{Q,\Gamma}\left(\norm{\nabla v}_{L^2(Q)}^2+\norm{v}_{L^2(\Gamma)}^2\right)
 \qquad\text{for all }v\in H^1(Q).
\end{equation}
Equation~\eqref{eq:weak} has a unique solution $u\in H^1(Q)$. The quantity $\T_\beta(Q,\Gamma)=\int_Q u\dd x$ satisfies $B_{Q,\Gamma}(u,u)=\T_\beta(Q,\Gamma)$ and
\begin{equation}\label{eq:primal}
 \T_\beta(Q,\Gamma)=\max_{v\in H^1(Q)}\left\{2\int_Q v\dd x-B_{Q,\Gamma}(v,v)\right\},
\end{equation}
where $u$ is the unique maximizer. Moreover $u>0$ in $Q$, and the trace of $u$ on every relatively open straight segment $e\subset\partial Q$ with $\mathcal{H}^1(e\cap\Gamma)=0$ has a strictly positive continuous representative.
\end{proposition}

\begin{proof}
If~\eqref{eq:poincare} failed, there would be a sequence $\{v_j\}\subset H^1(Q)$ with $\norm{v_j}_{L^2(Q)}=1$ and $\norm{\nabla v_j}_{L^2(Q)}+\norm{v_j}_{L^2(\Gamma)}\to 0$. Rellich compactness on the connected Lipschitz set $Q$ extracts a subsequence converging in $L^2(Q)$ and weakly in $H^1(Q)$ to a constant $c_0$. Trace continuity $H^1(Q)\to L^2(\Gamma)$ gives $c_0|\Gamma|^{1/2}=0$, which is impossible because $|\Gamma|>0$ and $|c_0|\,|Q|^{1/2}=1$.

By~\eqref{eq:poincare} and the trace inequality on $\Gamma$, the form $B_{Q,\Gamma}$ is bounded and coercive on $H^1(Q)$, and Lax--Milgram gives a unique $u\in H^1(Q)$ satisfying~\eqref{eq:weak}. Taking $\varphi=u$ in~\eqref{eq:weak} gives $B_{Q,\Gamma}(u,u)=\int_Q u\dd x$. The identity
\[
 2\int_Q v\dd x-B_{Q,\Gamma}(v,v)=B_{Q,\Gamma}(u,u)-B_{Q,\Gamma}(v-u,v-u)\qquad\bigl(v\in H^1(Q)\bigr)
\]
establishes~\eqref{eq:primal} and the uniqueness of its maximizer. Tested against $u_-:=\min(u,0)\in H^1(Q)$, equation~\eqref{eq:weak} reads $B_{Q,\Gamma}(u_-,u_-)=\int_Q u_-\dd x\leq 0$, so $u_-=0$ a.e.~in $Q$. Since $-\Delta u=1$ in $Q$, elliptic interior regularity and the strong maximum principle give $u>0$ in $Q$. For a relatively open straight segment $e\subset\partial Q$ with $\mathcal{H}^1(e\cap\Gamma)=0$ and $x_0\in e$, the boundary is locally straight and the weak Neumann condition holds on $e$. For sufficiently small $\rho>0$, even reflection across $e$ extends $u$ to a weak solution $\tilde u\geq 0$ of $-\Delta\tilde u=1$ on a disk $B(x_0,\rho)$, and the strong maximum principle gives $u(x_0)=\tilde u(x_0)>0$.
\end{proof}

For a finite disjoint union $Q=\bigcup_{i=1}^r V_i$ of connected Lipschitz domains and a measurable set $\Gamma\subseteq\partial Q$ with $|\Gamma\cap\partial V_i|>0$ for every $i$, we define the mixed problem componentwise, with Robin part $\Gamma\cap\partial V_i$ on $V_i$. Accordingly,
\[
 \T_\beta(Q,\Gamma)=\sum_{i=1}^r\T_\beta(V_i,\Gamma\cap\partial V_i).
\]
In the case $\Gamma=\partial Q$, we use the notation
\[
 \T_\beta(Q):=\T_\beta(Q,\partial Q)
\]
for the Robin torsional rigidity of $Q$, which coincides
with~\eqref{eq:Tdef} when $Q=\Omega$. The relaxation inequality below is the mixed version of the one used for Dirichlet--Neumann cells in \cite[Section~2]{BBF}, and the scaling identities track the change of the Robin parameter under dilations as in \cite[Proposition~4.2]{GHLY}.

\begin{lemma}\label{lem:scale}
Fix $\beta>0$.
\begin{enumerate}[label=\textup{(\roman*)}, leftmargin=2.2em]
\item If a bounded polygonal domain $Q$ with Robin part $\Gamma$ is partitioned into pairwise disjoint Lipschitz cells $Q_1,\dots,Q_k$ with $\overline{Q}=\bigcup_{j=1}^k\overline{Q}_j$ and $|\Gamma\cap\partial Q_j|>0$ for all $j$, then
\[
 \T_\beta(Q,\Gamma)\leq\sum_{j=1}^k\T_\beta(Q_j,\Gamma\cap\partial Q_j).
\]
\item For any measurable subset $\Gamma'\subseteq\Gamma$
satisfying
$\mathcal{H}^1(\Gamma'\cap\partial V)>0$
on each connected component $V$ of $Q$, we have
\[
 \T_\beta(Q,\Gamma)\leq\T_\beta(Q,\Gamma').
\]
\item For all $\lambda>0$,
\begin{equation}\label{eq:scaleboth}
 \T_\beta(\lambda Q,\lambda\Gamma)=\lambda^4\T_{\lambda\beta}(Q,\Gamma),\qquad
 \text{and}\qquad
 \T_\beta(\lambda Q,\lambda\Gamma)\geq\lambda^3\T_\beta(Q,\Gamma)\quad\text{whenever }\lambda\geq 1.
\end{equation}
\end{enumerate}
\end{lemma}

\begin{proof}
Every $v\in H^1(Q)$ restricts to $(v|_{Q_1},\dots,v|_{Q_k})\in\prod_{j=1}^k H^1(Q_j)$ without altering $\int_Q v\dd x$, $\int_Q|\nabla v|^2\dd x$ or $\int_\Gamma v^2\dd s$, and maximizing over $\prod_{j=1}^k H^1(Q_j)$ in~\eqref{eq:primal} proves~\textup{(i)}. Part~\textup{(ii)} holds because $B_{Q,\Gamma'}(v,v)\leq B_{Q,\Gamma}(v,v)$ for every $v\in H^1(Q)$.

In~\eqref{eq:scaleboth}, the first identity follows from substituting $v(x)=\lambda^2 w(x/\lambda)$ ($w\in H^1(Q)$) into~\eqref{eq:primal} on $(\lambda Q,\lambda\Gamma)$. For $\lambda\geq1$, insert the trial function $v(x)=\lambda u(x/\lambda)$, where $u$ solves~\eqref{eq:weak} on $(Q,\Gamma)$ and satisfies $B_{Q,\Gamma}(u,u)=\int_Q u\dd x=\T_\beta(Q,\Gamma)$, into~\eqref{eq:primal} on $(\lambda Q,\lambda\Gamma)$:
\begin{align*}
 \T_\beta(\lambda Q,\lambda\Gamma)
 &\geq 2\lambda^3\int_Q u\dd x-\lambda^2\int_Q|\nabla u|^2\dd x-\beta\lambda^3\int_\Gamma u^2\dd s\\
 &=\lambda^3\T_\beta(Q,\Gamma)+(\lambda^3-\lambda^2)\int_Q|\nabla u|^2\dd x
 \geq\lambda^3\T_\beta(Q,\Gamma).\qedhere
\end{align*}
\end{proof}

The comparison arguments in Sections~\ref{sec:triangles} and~\ref{sec:caps} use the dual formulation. Define the class of fluxes
\begin{equation}\label{eq:fluxspace}
 \begin{aligned}
 \mathcal{X}(Q,\Gamma)=\bigl\{\sigma\in H(\diver;Q):\ &\diver\sigma=-1\text{ in }Q,\\
 &\sigma\cdot\nu\in L^2(\partial Q),\quad
 \sigma\cdot\nu=0\text{ a.e. on }\partial Q\setminus\Gamma\bigr\},
 \end{aligned}
\end{equation}
where $\sigma\cdot\nu$ is the weak normal trace on $\partial Q$, represented by an $L^2(\partial Q)$ function. Equivalently, the normal trace conditions are expressed by the identity
\begin{equation}\label{eq:green}
 \int_Q(\sigma\cdot\nabla\varphi-\varphi)\dd x=\int_\Gamma(\sigma\cdot\nu)\varphi\dd s
 \qquad\text{for all }\varphi\in H^1(Q).
\end{equation}

\begin{lemma}[Complementary energy]\label{lem:dual}
For $(Q,\Gamma)$ as above and $\beta>0$,
\begin{equation}\label{eq:dual}
 \T_\beta(Q,\Gamma)=\min_{\sigma\in\mathcal{X}(Q,\Gamma)}
 \left\{\int_Q|\sigma|^2\dd x+\frac{1}{\beta}\int_\Gamma(\sigma\cdot\nu)^2\dd s\right\},
\end{equation}
attained at $\sigma=\nabla u$ for the solution $u$ of~\eqref{eq:weak}.
\end{lemma}

\begin{proof}
Pair any $\sigma\in\mathcal{X}(Q,\Gamma)$ with the solution $u$ of~\eqref{eq:weak} through~\eqref{eq:green} and apply Cauchy--Schwarz:
\begin{align*}
 \int_Q u\dd x
 &=\int_Q\sigma\cdot\nabla u\dd x-\int_\Gamma(\sigma\cdot\nu)u\dd s\\
 &\leq\left(\int_Q|\sigma|^2\dd x+\frac{1}{\beta}\int_\Gamma(\sigma\cdot\nu)^2\dd s\right)^{1/2}
      B_{Q,\Gamma}(u,u)^{1/2}.
\end{align*}
Since $B_{Q,\Gamma}(u,u)=\int_Q u\dd x>0$ by Proposition~\ref{prop:wellposed}, dividing by $B_{Q,\Gamma}(u,u)^{1/2}$ bounds the minimum in~\eqref{eq:dual} from below by $\T_\beta(Q,\Gamma)$. Conversely,~\eqref{eq:weak} shows that $\sigma=\nabla u$ belongs to $\mathcal{X}(Q,\Gamma)$ with $\sigma\cdot\nu=-\beta\mathbf{1}_\Gamma\operatorname{Tr}u$ on $\partial Q$, and its energy in~\eqref{eq:dual} equals $B_{Q,\Gamma}(u,u)=\T_\beta(Q,\Gamma)$.
\end{proof}
\section{Isosceles triangles: concavity in the apex angle}\label{sec:angular}

Throughout this section $I_{\theta,S}$ ($S>0$, $\theta\in(0,\pi)$) is the isosceles triangle of area $S$ and apex angle $\theta$ with the Robin condition on its base and homogeneous Neumann conditions on its two equal sides; the functions $H_\beta$ and $F_{\beta,A}$ are those introduced in~\eqref{eq:introHF}.

In the Dirichlet case, the concavity of the analogous function in the apex angle is proved in \cite[Theorem~8]{BBFlocal}; a related estimate for right triangles at fixed Robin parameter is given in \cite[Proposition~4.1]{GHLY}. Here the area $A\theta/(2\pi)$ is proportional to $\theta$, so rescaling the triangle to a fixed reference triangle changes the Robin parameter with $\theta$. The proof passes to the fixed triangle $D_0$ below and tracks this parameter.

\begin{theorem}\label{thm:concavity}
For all $A>0$ and $\beta>0$, the function $F_{\beta,A}$ belongs to $C^2(0,\pi)$, extends continuously to $[0,\pi)$ with $F_{\beta,A}(0)=0$, and satisfies
\begin{equation}\label{eq:strictconcavity}
 F_{\beta,A}''(\theta)<0\qquad\text{for all }\theta\in(0,\pi).
\end{equation}
\end{theorem}

Write $s=\theta/2\in(0,\pi/2)$ and put
\begin{equation}\label{eq:halfangle_params}
 c=\frac{A}{\pi}>0,\qquad a(s)=\tan s,\qquad r(s)=\sqrt{\frac{cs}{a(s)}},\qquad b(s)=\beta r(s),
\end{equation}
where $r(s)$ is the altitude of $I_{2s,cs}$ to its Robin base (so that $a(s)r(s)^2=cs$) and $b(s)$ is the rescaled Robin parameter. On $(0,\pi/2)$ introduce the positive smooth weights
\begin{equation}\label{eq:fgh}
 f(s)=\frac{s^2}{a(s)},\qquad g(s)=s^2 a(s)=a(s)^2 f(s),\qquad h(s)=\frac{f(s)}{b(s)}=\frac{\sqrt{sf(s)}}{\beta\sqrt{c}},
\end{equation}
and on the fixed right triangle $D_0=\{(x,y)\in\R^2 : 0<y<x<1\}$ set, for $v,w,\varphi\in H^1(D_0)$,
\begin{equation}\label{eq:Qforms}
 \Qx(v,w)=\int_{D_0}v_x w_x\dd x\dd y,\quad
 \Qy(v,w)=\int_{D_0}v_y w_y\dd x\dd y,\quad
 \Qg(v,w)=\int_0^1 v(1,y)w(1,y)\dd y,
\end{equation}
\begin{equation}\label{eq:ILforms}
 I(\varphi)=\int_{D_0}\varphi\dd x\dd y,\qquad
 L(\varphi)=-\frac{1}{2}\int_{D_0}y\varphi_y\dd x\dd y.
\end{equation}
We abbreviate $\Qx(v)=\Qx(v,v)$, $\Qy(v)=\Qy(v,v)$ and $\Qg(v)=\Qg(v,v)$, and define
\begin{equation}\label{eq:Bs}
 \mathcal{B}_s(w,\varphi)=\frac{1}{f(s)}\Qx(w,\varphi)+\frac{1}{g(s)}\Qy(w,\varphi)+\frac{1}{h(s)}\Qg(w,\varphi),
 \qquad w,\varphi\in H^1(D_0).
\end{equation}

The reduction to the fixed triangle and the choice of the subtracted profile follow \cite[Section~6]{BBFlocal} and \cite[Section~3]{GHLY}; the weights $f,g,h$ carry the dependence on the angle and on the Robin parameter.

\begin{lemma}\label{lem:pullback}
For each $s\in(0,\pi/2)$ there is a unique $U_s\in H^1(D_0)$ solving
\begin{equation}\label{eq:Uweak}
 \mathcal{B}_s(U_s,\varphi)=L(\varphi)\qquad\text{for all }\varphi\in H^1(D_0),
\end{equation}
and $s\mapsto U_s$ lies in $C^2((0,\pi/2);H^1(D_0))$. The quantities
\begin{equation}\label{eq:EXYZ}
 E_x(s)=\frac{48}{f(s)}\Qx(U_s),\quad
 E_y(s)=\frac{48}{g(s)}\Qy(U_s),\quad
 E_\Gamma(s)=\frac{48}{h(s)}\Qg(U_s),\quad
 K(s)=48L(U_s)
\end{equation}
satisfy $K(s)=E_x(s)+E_y(s)+E_\Gamma(s)>0$ and
\begin{equation}\label{eq:FK}
 F_{\beta,A}(2s)=\frac{c^2}{24}\bigl(3f(s)+12h(s)+K(s)\bigr).
\end{equation}
\end{lemma}

\begin{proof}
By uniqueness in Proposition~\ref{prop:wellposed}, the torsion function $u$ of $I_{2s,cs}$ is even across the altitude, so $F_{\beta,A}(2s)$ is twice the rigidity of one half of the triangle, a right triangle with homogeneous Neumann data on both its hypotenuse and the altitude cut. Under the pullback $(x,y)\mapsto(rx,ray)$ from $D_0$ to this half-triangle, the function $v(x,y)=r^{-2}u(rx,ray)\in H^1(D_0)$ solves
\begin{equation}\label{eq:pullangular}
 \Qx(v,\varphi)+a^{-2}\Qy(v,\varphi)+b\Qg(v,\varphi)=I(\varphi)\qquad\text{for all }\varphi\in H^1(D_0),
\end{equation}
where the area Jacobian is $ar^2$, the partial derivatives scale by $r^{-1}$ and $(ar)^{-1}$, and the vertical Robin leg has length $ar$. From $ar^4=a(cs/a)^2=c^2 f(s)$ we have $F_{\beta,A}(2s)=2ar^4 I(v)=2c^2 f(s)I(v)$.

Put $p_b(x)=\frac{1-x^2}{4}+\frac{1}{2b}$ and $q=v-p_b$. For every $\varphi\in H^1(D_0)$,
\begin{equation}\label{eq:Idecomp}
 I(\varphi)=-\frac{1}{2}\int_{D_0}(x\varphi_x+y\varphi_y)\dd x\dd y+\frac{1}{2}\int_0^1\varphi(1,y)\dd y
 =\Qx(p_b,\varphi)+b\Qg(p_b,\varphi)+L(\varphi),
\end{equation}
obtained by integrating $\frac{1}{2}\diver(x,y)\varphi$ over $D_0$: the field $(x,y)$ is tangential to $y=0$ and $y=x$ and has normal component $1$ on $x=1$. Subtracting~\eqref{eq:Idecomp} from~\eqref{eq:pullangular} gives
\begin{equation}\label{eq:qweak}
 \Qx(q,\varphi)+a^{-2}\Qy(q,\varphi)+b\Qg(q,\varphi)=L(\varphi)\qquad\text{for all }\varphi\in H^1(D_0).
\end{equation}
We claim that $I(q)=L(q)$. Both $L(p_b)$ and $\Qy(q,p_b)$ vanish because $p_b$ is independent of $y$, so $\varphi=p_b$ in~\eqref{eq:qweak} leaves $\Qx(q,p_b)+b\Qg(q,p_b)=0$, and $\varphi=q$ in~\eqref{eq:Idecomp} reduces to $I(q)=L(q)$. Direct integration gives $I(p_b)=\int_0^1 x\bigl(\frac{1-x^2}{4}+\frac{1}{2b}\bigr)\dd x=\frac{1}{16}+\frac{1}{4b}$, hence
\begin{equation}\label{eq:splitI}
 I(v)=I(p_b)+I(q)=\frac{1}{16}+\frac{1}{4b}+L(q).
\end{equation}

Rescale $q$ to $U_s=f(s)q$; since $g=a^2 f$ and $h=f/b$, this turns~\eqref{eq:qweak} into~\eqref{eq:Uweak}. The form $\mathcal{B}_s$ is uniformly coercive on $H^1(D_0)$ over compact subintervals of $(0,\pi/2)$ (Proposition~\ref{prop:wellposed}), because $f^{-1},g^{-1},h^{-1}$ are smooth with positive lower bounds. Its inverse $\mathcal{B}_s^{-1}=\bigl(\Id+\mathcal{B}_{s_0}^{-1}(\mathcal{B}_s-\mathcal{B}_{s_0})\bigr)^{-1}\mathcal{B}_{s_0}^{-1}$ is smooth in operator norm near each $s_0\in(0,\pi/2)$ by a Neumann-series expansion, so $s\mapsto U_s$ is a $C^2((0,\pi/2);H^1(D_0))$ map. Taking $\varphi=U_s$ in~\eqref{eq:Uweak} gives $K(s)=48\mathcal{B}_s(U_s,U_s)=E_x(s)+E_y(s)+E_\Gamma(s)>0$ because $L\neq0$. Formula~\eqref{eq:FK} follows from $F_{\beta,A}(2s)=2c^2 f I(v)$, equation~\eqref{eq:splitI}, $1/b=h/f$ and $L(q)=K/(48f)$.
\end{proof}

The derivative estimates below follow \cite[Section~6]{BBFlocal}, with an additional weight for the Robin boundary term; they must accommodate the parameter $\kappa=1+4/b\geq1$.

\begin{lemma}\label{lem:Kbounds}
With primes for $s$-derivatives on $(0,\pi/2)$,
\begin{equation}\label{eq:Ksecond}
 K''(s)\leq\frac{f''(s)}{f(s)}E_x(s)+\frac{g''(s)}{g(s)}E_y(s)+\frac{h''(s)}{h(s)}E_\Gamma(s).
\end{equation}
Put $\xi=a(s)^2$, $\kappa=1+\frac{4}{b(s)}>1$ and $M=\frac{K(s)}{f(s)\kappa}$. Then
\begin{equation}\label{eq:Minterval}
 E_y(s)\leq f(s)\kappa\,M(1-M),\qquad
 \frac{\xi}{\xi+4\kappa}\leq M\leq\frac{\xi}{\xi+\kappa}.
\end{equation}
\end{lemma}

\begin{proof}
Differentiation of~\eqref{eq:Uweak} in $s$ gives $\mathcal{B}_s(U_s',\varphi)=-\mathcal{B}_s'(U_s,\varphi)$ for all $\varphi\in H^1(D_0)$, and $K(s)=48L(U_s)$ has derivatives
\[
 K'(s)=-48\mathcal{B}_s'(U_s,U_s),\qquad
 K''(s)=48\bigl(2\mathcal{B}_s(U_s',U_s')-\mathcal{B}_s''(U_s,U_s)\bigr).
\]
Write $\mathcal{B}_s=\sum_{j=1}^3 p_j B_j$ with $(B_1,B_2,B_3)=(\Qx,\Qy,\Qg)$ and $p_j=1/\ell_j$ for $(\ell_1,\ell_2,\ell_3)=(f,g,h)$. At $\varphi=U_s'$, Cauchy--Schwarz on each nonnegative form $B_j$ and then across $j=1,2,3$ gives
\[
 \mathcal{B}_s(U_s',U_s')^2=\left(\sum_{j=1}^3 p_j' B_j(U_s,U_s')\right)^2
 \leq\left(\sum_{j=1}^3\frac{(p_j')^2}{p_j}B_j(U_s,U_s)\right)\mathcal{B}_s(U_s',U_s'),
\]
so $\mathcal{B}_s(U_s',U_s')\leq\sum_{j=1}^3\frac{(p_j')^2}{p_j}B_j(U_s,U_s)$, whether $\mathcal{B}_s(U_s',U_s')$ vanishes or not. Substituting $\frac{2(p_j')^2}{p_j}-p_j''=\frac{\ell_j''}{\ell_j^2}=\frac{\ell_j''}{\ell_j}p_j$ into the expression for $K''(s)$ establishes~\eqref{eq:Ksecond}.

For~\eqref{eq:Minterval}, rewrite $L$ as
\begin{equation}\label{eq:altL}
 L(\varphi)=\int_{D_0}\left(y-\frac{x}{2}\right)\varphi_x\dd x\dd y
 +\int_0^1\left(\frac{1}{2}-y\right)\varphi(1,y)\dd y,\qquad\varphi\in H^1(D_0),
\end{equation}
which follows by integrating $\diver\bigl((y-\frac{x}{2},\frac{y}{2})\varphi\bigr)$ over $D_0$: the field $(y-\frac{x}{2},\frac{y}{2})$ is divergence-free, tangential to $y=0$ and $y=x$, and has normal component $y-\frac{1}{2}$ on $x=1$. Since
\[
 \int_{D_0}\frac{y^2}{4}\dd x\dd y=\frac{1}{48},\qquad
 \int_{D_0}\left(y-\frac{x}{2}\right)^2\dd x\dd y=\frac{1}{48},\qquad
 \int_0^1\left(\frac{1}{2}-y\right)^2\dd y=\frac{1}{12},
\]
Cauchy--Schwarz applied to $K=48L(U_s)$ in~\eqref{eq:ILforms} and in~\eqref{eq:altL} gives
\begin{equation}\label{eq:KCS}
 K^2\leq g E_y,\qquad
 K^2\leq(f+4h)(E_x+E_\Gamma)=f\kappa(K-E_y),
\end{equation}
where $f+4h=f(1+4/b)=f\kappa$ and $E_x+E_\Gamma=K-E_y$. The second inequality in~\eqref{eq:KCS} gives $E_y\leq K-K^2/(f\kappa)=f\kappa M(1-M)$. Combined with $K^2\leq g E_y=\xi f E_y$, this implies $(f\kappa M)^2\leq\xi f^2\kappa M(1-M)$, and cancelling $f^2\kappa M>0$ leaves $\kappa M\leq\xi(1-M)$, that is, $M\leq\xi/(\xi+\kappa)$.

For the lower bound on $M$, take the trial polynomial
\[
 e_b(x,y)=\frac{1-x^2}{4}+y(x-1)+\frac{1/2-y}{b},
\]
whose derivatives and trace at $x=1$ are $(e_b)_x=y-x/2$, $(e_b)_y=x-1-1/b$ and $e_b(1,y)=(1/2-y)/b$. Set $d=4/b=\kappa-1>0$. Direct integration on $D_0$ gives
\begin{align*}
 48L(e_b)&=1+d=\kappa,\qquad
 48\bigl(\Qx(e_b)+b\Qg(e_b)\bigr)=1+d=\kappa,\\
 48\Qy(e_b)&=4+4d+\frac{3}{2}d^2\leq 4(1+d)^2=4\kappa^2.
\end{align*}
By~\eqref{eq:Uweak} and Cauchy--Schwarz, $K(s)=48L(U_s)\geq 48L(e_b)^2/\mathcal{B}_s(e_b,e_b)$. With $g=\xi f$ and $h=f/b$,
\[
 K(s)\geq\frac{\bigl(48L(e_b)\bigr)^2}{f^{-1}\cdot 48\bigl(\Qx(e_b)+b\Qg(e_b)\bigr)+(\xi f)^{-1}\cdot 48\Qy(e_b)}
 \geq\frac{f\kappa^2}{\kappa+4\kappa^2/\xi},
\]
and division by $f\kappa$ gives $M\geq\xi/(\xi+4\kappa)$.
\end{proof}

\begin{lemma}\label{lem:trig}
For $s\in(0,\pi/2)$, $a=\tan s$ and $\xi=a^2$, let
\begin{equation}\label{eq:agd_def}
 \alpha(s)=-\frac{f''(s)}{f(s)},\qquad
 \gamma(s)=-\frac{h''(s)}{h(s)},\qquad
 \delta(s)=\frac{g''(s)}{g(s)},
\end{equation}
and for $\xi>0$ and $\kappa\geq 1$, set
\begin{equation}\label{eq:ECdef}
 \mathcal{E}_\xi(\kappa)=\kappa\max_{\frac{\xi}{\xi+4\kappa}\leq m\leq\frac{\xi}{\xi+\kappa}} m(1-m),\qquad
 C(\xi)=\begin{cases}
 \dfrac{2\xi^2}{(1+\xi)^3}, & 0<\xi\leq 1,\\[8pt]
 \dfrac{1}{4}, & 1<\xi\leq 4,\\[8pt]
 \dfrac{8}{27}, & \xi>4.
 \end{cases}
\end{equation}
Then for all $s\in(0,\pi/2)$ and $\kappa\geq 1$:
\begin{enumerate}[label=\textup{(\roman*)}, leftmargin=2.2em]
\item $\alpha(s)>0$, $\gamma(s)>0$ and $\delta(s)>0$.
\item $\mathcal{E}_\xi(\kappa)\leq\mathcal{E}_\xi(1)+(\kappa-1)C(\xi)$.
\item $\delta(s)\mathcal{E}_\xi(1)<3\alpha(s)$ and $\delta(s)C(\xi)<3\gamma(s)$.
\end{enumerate}
\end{lemma}

\begin{proof}
Two differentiations of~\eqref{eq:fgh} with $a'=1+a^2$ and $h=(\beta\sqrt{c})^{-1}(sf)^{1/2}$ give
\begin{align}
 \alpha(s)&=\frac{4(1+a^2)}{as}-\frac{2}{s^2}-\frac{2(1+a^2)}{a^2},\label{eq:alpha}\\
 \gamma(s)&=\frac{\alpha(s)}{2}+\frac{1}{4}\left(\frac{1+a^2}{a}-\frac{1}{s}\right)^2,\label{eq:gamma}\\
 \delta(s)&=\frac{2}{s^2}+\frac{4(1+a^2)}{as}+2(1+a^2).\label{eq:delta}
\end{align}
In~\eqref{eq:ECdef}, $m(1-m)$ attains its maximum over $[\frac{\xi}{\xi+4\kappa},\frac{\xi}{\xi+\kappa}]$ at $m=1/2$ when $\kappa\leq\xi\leq 4\kappa$, and at the nearer endpoint otherwise:
\begin{equation}\label{eq:Epiece}
 \mathcal{E}_\xi(\kappa)=\begin{cases}
 \dfrac{4\xi\kappa^2}{(\xi+4\kappa)^2}, & 4\kappa\leq\xi,\\[8pt]
 \dfrac{\kappa}{4}, & \kappa\leq\xi\leq 4\kappa,\\[8pt]
 \dfrac{\xi\kappa^2}{(\xi+\kappa)^2}, & \xi\leq\kappa.
 \end{cases}
\end{equation}
On $[1,\infty)$ the map $\kappa\mapsto\mathcal{E}_\xi(\kappa)$ is $C^1$, with branch derivatives $\frac{8\xi^2\kappa}{(\xi+4\kappa)^3}$, $\frac{1}{4}$ and $\frac{2\xi^2\kappa}{(\xi+\kappa)^3}$ matching at $\kappa=\xi/4$ and $\kappa=\xi$. We have $\frac{8\xi^2\kappa}{(\xi+4\kappa)^3}\leq\frac{8}{27}$ for all $\kappa>0$, with equality at $\kappa=\xi/8$. For $\kappa\geq\xi$ the ratio $\frac{2\xi^2\kappa}{(\xi+\kappa)^3}$ decreases strictly in $\kappa$, so it does not exceed $\frac{1}{4}$ (its value at $\kappa=\xi$) when $\xi>1$, and does not exceed $\frac{2\xi^2}{(1+\xi)^3}$ (its value at $\kappa=1$) when $0<\xi\leq 1$. In all three $\xi$-intervals, $\partial_\kappa\mathcal{E}_\xi(\kappa)\leq C(\xi)$ on $[1,\infty)$, and integration over $[1,\kappa]$ proves~\textup{(ii)}.

Following the normalization in~\cite[Section~6]{BBFlocal}, introduce $w=a/s=a/\arctan a$ and put
\begin{align*}
 \mathsf{A}=\frac{a^2\alpha}{2}&=-w^2+2(1+\xi)w-(1+\xi),\\
 \mathsf{G}=\frac{a^2\gamma}{2}&=\frac{1}{2}\mathsf{A}+\frac{1}{8}(1+\xi-w)^2
 =\frac{1}{8}\bigl[-3w^2+6(1+\xi)w+(1+\xi)(\xi-3)\bigr],\\
 \mathsf{D}=\frac{a^2\delta}{2}&=w^2+2(1+\xi)w+\xi(1+\xi).
\end{align*}
We have
\begin{equation}\label{eq:wbound}
 1<w\leq 1+\frac{\xi}{3}\qquad(a>0),
\end{equation}
because $\frac{3a}{3+a^2}\leq\arctan a<a$ for $a>0$: both differences vanish at $a=0$ and $\frac{\dd}{\dd a}(\arctan a-\frac{3a}{3+a^2})=\frac{4a^4}{(1+a^2)(3+a^2)^2}\geq 0$, while $(1+a^2)^{-1}<1$. At fixed $\xi>0$, both $\partial_w\mathsf{A}=2(1+\xi-w)$ and $\partial_w\mathsf{G}=\frac{3}{4}(1+\xi-w)$ are positive on $(1,1+\xi/3]$, so
\begin{equation}\label{eq:AGlower}
 \mathsf{A}>\mathsf{A}|_{w=1}=\xi>0,\qquad
 \mathsf{G}>\mathsf{G}|_{w=1}=\frac{\xi(\xi+4)}{8}>0.
\end{equation}
Together with $\mathsf{D}>0$, inequality~\eqref{eq:AGlower} proves~\textup{(i)}. Claim~\textup{(iii)} is equivalent to
\begin{equation}\label{eq:scalarfinal}
 \mathcal{E}_\xi(1)\mathsf{D}<3\mathsf{A},\qquad C(\xi)\mathsf{D}<3\mathsf{G}.
\end{equation}

\smallskip
\noindent\emph{Case 1: $0<\xi\leq 1$.}
Here $\mathcal{E}_\xi(1)=\frac{\xi}{(1+\xi)^2}$ and $C(\xi)=\frac{2\xi^2}{(1+\xi)^3}$. Since $\mathsf{D}$ increases with $w>0$, bound~\eqref{eq:wbound} and~\eqref{eq:AGlower} give
\[
 \mathsf{D}\leq\mathsf{D}\big|_{w=1+\xi/3}=3+\frac{13}{3}\xi+\frac{16}{9}\xi^2<3(1+\xi)^2,
\]
hence $\mathcal{E}_\xi(1)\mathsf{D}<3\xi<3\mathsf{A}$. Put $Q_\xi(w)=3(1+\xi)^3\mathsf{G}-2\xi^2\mathsf{D}$. Its $w^2$-coefficient $-\frac{9}{8}(1+\xi)^3-2\xi^2$ is negative, so $Q_\xi$ is concave in $w$ and attains its minimum over $[1,1+\xi/3]$ at an endpoint, where direct expansion gives
\begin{align*}
 Q_\xi(1)&=\frac{\xi}{8}\bigl[3\xi^4+5\xi^3+3(1-\xi)(4+\xi)\bigr]>0,\\
 Q_\xi(1+\xi/3)&=\frac{\xi}{18}\bigl[18\xi^4+14\xi^3+(1-\xi)(27+18\xi-3\xi^2)\bigr]>0
\end{align*}
for $\xi\in(0,1]$, since $1-\xi\geq0$ and $27+18\xi-3\xi^2>0$. Thus $Q_\xi>0$ on $(1,1+\xi/3]$ and $C(\xi)\mathsf{D}<3\mathsf{G}$.

\smallskip
\noindent\emph{Case 2: $1\leq\xi\leq 4$.}
Now $\mathcal{E}_\xi(1)=C(\xi)=1/4$. Bounds~\eqref{eq:wbound} and~\eqref{eq:AGlower} give $8(\mathsf{G}-\mathsf{A})=(1+\xi-w)^2-4\mathsf{A}<\xi^2-4\xi=\xi(\xi-4)\leq 0$, so $\mathsf{G}<\mathsf{A}$ and~\eqref{eq:scalarfinal} reduces to $12\mathsf{G}-\mathsf{D}>0$. The quadratic $w\mapsto 12\mathsf{G}-\mathsf{D}$ has $w^2$-coefficient $-11/2<0$ and endpoint values
\[
 (12\mathsf{G}-\mathsf{D})\big|_{w=1}=\frac{\xi^2+6\xi-6}{2},\qquad
 (12\mathsf{G}-\mathsf{D})\big|_{w=1+\xi/3}=\frac{20\xi^2+15\xi-27}{9},
\]
both of which increase with $\xi\geq1$ from their positive values $1/2$ and $8/9$ at $\xi=1$, so $12\mathsf{G}-\mathsf{D}>0$ on $[1,4]$.

\smallskip
\noindent\emph{Case 3: $\xi\geq 4$.}
Here $a\geq2$, $\mathcal{E}_\xi(1)=\frac{4a^2}{(a^2+4)^2}$ and $C(\xi)\leq\frac{8}{27}$. From $\tan 1<2\leq a$ we have $1<\arctan 2\leq\arctan a<\frac{\pi}{2}<\frac{5}{3}$ and
\begin{equation}\label{eq:wlarge}
 \frac{3a}{5}<w<a.
\end{equation}
Since $(2a-1)(a-2)\geq0$ implies $5a\leq2(1+a^2)=2(1+\xi)$, we have $w^2<aw\leq\frac{2}{5}(1+\xi)w$; together with $w>3a/5$ this gives
\begin{align*}
 4a\mathsf{A}-\mathsf{D}
 &=(1+\xi)\bigl[(8a-2)w-4a-a^2\bigr]-(4a+1)w^2\\
 &\geq(1+\xi)\left[\frac{32a-12}{5}w-4a-a^2\right]\\
 &\geq\frac{(1+\xi)a}{25}(71a-136)>0
\end{align*}
for all $a\geq2$. Thus $\mathsf{D}<4a\mathsf{A}$. The AM--GM inequality on $a$ and $8/a$ gives $\frac{(a^2+4)^2}{a^3}=a+\frac{8}{a}+\frac{16}{a^3}>4\sqrt{2}>\frac{16}{3}$, so $\mathcal{E}_\xi(1)\mathsf{D}<\frac{16a^3}{(a^2+4)^2}\mathsf{A}<3\mathsf{A}$. Since $C(\xi)\leq\frac{8}{27}$ and $\frac{80}{27}<3$, the second inequality in~\eqref{eq:scalarfinal} reduces to $10\mathsf{G}-\mathsf{D}>0$: the estimate $w^2\leq\frac{1}{2}(1+\xi)w$ gives
\[
 8\mathsf{G}\geq(1+\xi)\left(\frac{9}{2}w+\xi-3\right),\qquad
 \mathsf{D}\leq(1+\xi)\left(\frac{5}{2}w+\xi\right),
\]
and $w>1$ with $\xi\geq4$ gives
\[
 10\mathsf{G}-\mathsf{D}\geq(1+\xi)\left(\frac{25}{8}w+\frac{\xi}{4}-\frac{15}{4}\right)
 >\frac{3}{8}(1+\xi)>0.\qedhere
\]
\end{proof}

\begin{proof}[Proof of Theorem~\ref{thm:concavity}]
Lemma~\ref{lem:pullback} gives $F_{\beta,A}\in C^2(0,\pi)$ and~\eqref{eq:FK}. Let $s=\theta/2\in(0,\pi/2)$. Since $\alpha=-f''/f>0$ and $\gamma=-h''/h>0$ by Lemma~\ref{lem:trig}\textup{(i)}, while $E_x,E_\Gamma\geq0$, bounds~\eqref{eq:Ksecond},~\eqref{eq:Minterval} and~\eqref{eq:ECdef} give
\[
 K''(s)\leq -\alpha(s)E_x(s)+\delta(s)E_y(s)-\gamma(s)E_\Gamma(s)\leq\delta(s)f(s)\mathcal{E}_\xi(\kappa).
\]
From $12h=12f/b=3f(\kappa-1)$ we have $3f''=-3\alpha f$ and $12h''=-12\gamma h=-3\gamma(\kappa-1)f$. Combining these identities with Lemma~\ref{lem:trig}\textup{(ii)}--\textup{(iii)}, $f(s)>0$ and $\kappa-1=4/b(s)>0$ gives
\begin{align*}
 (3f+12h+K)''(s)
 &\leq f(s)\bigl[-3\alpha(s)-3\gamma(s)(\kappa-1)+\delta(s)\mathcal{E}_\xi(\kappa)\bigr]\\
 &\leq f(s)\Bigl[\bigl(\delta(s)\mathcal{E}_\xi(1)-3\alpha(s)\bigr)
   +(\kappa-1)\bigl(\delta(s)C(\xi)-3\gamma(s)\bigr)\Bigr]<0,
\end{align*}
so $F_{\beta,A}''(\theta)=\frac{c^2}{96}(3f+12h+K)''(\theta/2)<0$ on $(0,\pi)$ by~\eqref{eq:FK}.

Near $s=0$, bound~\eqref{eq:Minterval} gives $0<K(s)\leq f(s)\kappa=f(s)+4h(s)$, and $f(s),h(s)=O(s)$ as $s\downarrow0$ by~\eqref{eq:fgh}, so~\eqref{eq:FK} gives $\lim_{\theta\downarrow0}F_{\beta,A}(\theta)=0$.
\end{proof}

Theorem~\ref{thm:concavity} has two consequences used below.

\begin{corollary}\label{cor:angle}
Fix $\beta>0$.
\begin{enumerate}[label=\textup{(\roman*)}, leftmargin=2.2em]
\item Whenever $S>0$ and $0<\theta_1<\theta_2<\pi$,
\begin{equation}\label{eq:fixedangle}
 H_\beta(S,\theta_2)<\sqrt{\frac{\theta_1}{\theta_2}}\,H_\beta(S,\theta_1)<H_\beta(S,\theta_1).
\end{equation}
\item Whenever $\theta\in(0,\pi)$ and $S_1,S_2>0$,
\begin{equation}\label{eq:superadd}
 H_\beta(S_1,\theta)+H_\beta(S_2,\theta)<H_\beta(S_1+S_2,\theta).
\end{equation}
\end{enumerate}
\end{corollary}

\begin{proof}
Since $F_{\beta,A}$ is strictly concave on $(0,\pi)$ with $F_{\beta,A}(0)=0$, the ratio $\theta\mapsto F_{\beta,A}(\theta)/\theta$ decreases strictly on $(0,\pi)$. Put $A=2\pi S/\theta_1$ and $\lambda=\sqrt{\theta_2/\theta_1}>1$. Because $I_{\theta_2,A\theta_2/(2\pi)}=\lambda I_{\theta_2,S}$, Lemma~\ref{lem:scale}\textup{(iii)} gives
\[
 H_\beta(S,\theta_2)\leq\lambda^{-3}H_\beta(\lambda^2 S,\theta_2)=\lambda^{-3}F_{\beta,A}(\theta_2)
 <\lambda^{-3}\frac{\theta_2}{\theta_1}F_{\beta,A}(\theta_1)
 =\sqrt{\frac{\theta_1}{\theta_2}}\,H_\beta(S,\theta_1),
\]
which is~\eqref{eq:fixedangle}. For~\eqref{eq:superadd}, put $S=S_1+S_2$: applying Lemma~\ref{lem:scale}\textup{(iii)} to $I_{\theta,S}=(S/S_i)^{1/2}I_{\theta,S_i}$ gives $H_\beta(S_i,\theta)\leq(S_i/S)^{3/2}H_\beta(S,\theta)$ for $i=1,2$, and $(S_1/S)^{3/2}+(S_2/S)^{3/2}<1$.
\end{proof}
\section{Comparison for triangles}\label{sec:triangles}

We compare mixed triangles $T\subset\R^2$ of area $S>0$ and apex angle $\theta\in(0,\pi)$. The Dirichlet analogue is proved in~\cite[Theorem~7]{BBFlocal} and~\cite[Theorem~23(i)]{BBF}.

\begin{theorem}\label{thm:triangle}
Let $T\subset\R^2$ be a triangle of area $S>0$ with interior angle $\theta\in(0,\pi)$ at one vertex, equipped with homogeneous Neumann conditions on the two sides meeting at that vertex and the Robin condition ($\beta>0$) on the opposite base $\Gamma$. Then
\begin{equation}\label{eq:triangle}
 \T_\beta(T,\Gamma)\leq H_\beta(S,\theta),
\end{equation}
with equality if and only if $T$ is isosceles with apex angle $\theta$.
\end{theorem}

\subsection{Triangles with an interior altitude foot}

We cut $T$ along the altitude and adapt the relaxation argument in the proof of~\cite[Theorem~23]{BBF}, using the Robin inequalities of~\cite[Propositions~4.1 and~4.2]{GHLY}.

\begin{proposition}\label{prop:intfoot}
Assume the orthogonal projection of the Neumann--Neumann vertex $O$ of $T$ onto the line supporting $\Gamma$ lies in the open segment $\Gamma$. Then~\eqref{eq:triangle} holds, with equality if and only if $T$ is isosceles with apex angle $\theta$.
\end{proposition}

\begin{proof}
Write $r=\dist(O,\Gamma)>0$ for the altitude; since the foot lies in $\Gamma$, it splits $\theta=\alpha_1+\alpha_2$ with $\alpha_1,\alpha_2\in(0,\pi/2)$. Set
\[
 a_i=\tan\alpha_i\quad(i=1,2),\qquad t=\tan\frac{\theta}{2},\qquad
 z=\frac{a_1+a_2}{2t},\qquad b=\beta r.
\]
Strict convexity of $\tan$ on $(0,\pi/2)$ gives $z\geq 1$, with equality only when $\alpha_1=\alpha_2$. Here $S=\frac{1}{2}r^2(a_1+a_2)=r^2 tz$, and $I_{\theta,S}$ has altitude $r\sqrt{z}$ and rescaled Robin parameter $b\sqrt{z}$.

For $a,b>0$, let
\[
 D_a=\{(x,y)\in\R^2:0<x<1,\ 0<y<ax\},
 \qquad \Gamma_a=\{1\}\times(0,a),
\]
and set $h_b(a)=\T_b(D_a,\Gamma_a)$. For each $b>0$ the map
\begin{equation}\label{eq:known1}
 \alpha\longmapsto h_b(\tan\alpha)-c_b\tan\alpha
 \quad\text{is strictly concave on }\Bigl(0,\frac{\pi}{2}\Bigr),\qquad c_b=\frac{1}{8}+\frac{3}{8b},
\end{equation}
and for all $a,b>0$ and $z\geq 1$,
\begin{equation}\label{eq:known2}
 z^2 h_{b\sqrt{z}}(a)-h_b(a)-ac_b(z-1)
 \geq\frac{a}{16}(z-1)^2+\frac{a}{8b}(2z^{3/2}-3z+1)\geq 0
\end{equation}
(since $2z^{3/2}-3z+1$ vanishes at $z=1$ with derivative $3(z^{1/2}-1)\geq 0$ on $[1,\infty)$). By Lemma~\ref{lem:scale}\textup{(i)} and~\textup{(iii)} along the altitude cut,~\eqref{eq:known1} at $(\alpha_1+\alpha_2)/2=\theta/2$, and~\eqref{eq:known2} at $a=t$,
\begin{align*}
 \T_\beta(T,\Gamma)
 &\leq r^4\bigl[h_b(a_1)+h_b(a_2)\bigr]\\
 &\leq 2r^4\bigl[h_b(t)+tc_b(z-1)\bigr]\\
 &\leq 2r^4 z^2 h_{b\sqrt{z}}(t)=H_\beta(S,\theta),
\end{align*}
with the second step strict whenever $\alpha_1\neq\alpha_2$.
\end{proof}

\subsection{Non-obtuse apex angles}

Assume $\theta\in(0,\pi/2]$. Place the Neumann--Neumann vertex at the origin in orthonormal coordinates $(X,Y)\in\R^2$ with $\Gamma$ on the line $X=r$ ($r>0$):
\begin{equation}\label{eq:Tcoords}
 T=\bigl\{(X,Y)\in\R^2 : 0<X<r,\ (m-a)X<Y<(m+a)X\bigr\},\qquad S=|T|=r^2 a,
\end{equation}
with $a>0$ and $m\in\R$. Set $t=\tan(\theta/2)\in(0,1]$ and $z=\cot\theta=\frac{1-t^2}{2t}\geq 0$. The lateral direction vectors $(1,m-a)$ and $(1,m+a)$ have inner product $1+m^2-a^2$ and determinant $2a$, so $\cot\theta=\frac{1+m^2-a^2}{2a}$, or equivalently
\begin{equation}\label{eq:geomtri}
 1+m^2=a^2+2az,\qquad m^2=(a-t)\Bigl(a+\frac{1}{t}\Bigr),\qquad a\geq t,
\end{equation}
and $T$ is isosceles with apex angle $\theta$ if and only if $(a,m)=(t,0)$.

On $D_*=\{(x,y)\in\R^2 : 0<x<1,\ -x<y<x\}$, equip the subspace
\[
 \mathcal{V}=\bigl\{\phi\in H^1(D_*) : \phi=0\text{ on }y=\pm x,\ \phi(1,\cdot)\in H^1_0(-1,1)\bigr\}
\]
with the complete norm $(\norm{\phi}_{H^1(D_*)}^2+\norm{\phi_y(1,\cdot)}_{L^2(-1,1)}^2)^{1/2}$, and define
\begin{equation}\label{eq:Qstar}
\begin{aligned}
 \Qxs(\phi)&=\int_{D_*}\phi_x^2\dd x\dd y,\qquad &
 \Qys(\phi)&=\int_{D_*}\phi_y^2\dd x\dd y,\\
 \Qxys(\phi)&=\int_{D_*}\phi_x\phi_y\dd x\dd y,\qquad &
 \Qgs(\phi)&=\int_{-1}^1\phi_y(1,y)^2\dd y.
\end{aligned}
\end{equation}

\begin{lemma}\label{lem:stream}
For $T$ as in~\eqref{eq:Tcoords}--\eqref{eq:geomtri} with $\theta\in(0,\pi/2]$, $S=r^2 a$, and $\eta=\frac{1}{\beta\sqrt{S}}$,
\begin{equation}\label{eq:dualP}
 \frac{\T_\beta(T,\Gamma)}{S^2}=\frac{a}{6}+\frac{z}{4}+\frac{\eta}{2\sqrt{a}}-\mathcal{P}_{a,m},
\end{equation}
where $\mathcal{P}_{a,m}$ is the uniquely attained maximum
\begin{align}\label{eq:defP}
 \mathcal{P}_{a,m}=\max_{\phi\in\mathcal{V}}\bigg\{
 &\int_{-1}^1(m+ay)\phi(1,y)\dd y
 -a\Qxs(\phi)+2m\Qxys(\phi)\notag\\
 &-(a+2z)\Qys(\phi)-\frac{\eta}{\sqrt{a}}\Qgs(\phi)\bigg\}.
\end{align}
\end{lemma}

\begin{proof}
Let $J=\begin{psmallmatrix}0 & -1\\ 1 & 0\end{psmallmatrix}$ and $\sigma_0(X,Y)=-\frac{1}{2}(X,Y)\in\mathcal{X}(T,\Gamma)$ (since $\diver\sigma_0=-1$ and $\sigma_0\cdot\nu=0$ along both rays through $(0,0)$). Put
\[
 \mathcal{W}(T)=\bigl\{\Phi\in H^1(T) : \Phi=0\text{ on }\partial T\setminus\Gamma,\ \Phi|_\Gamma\in H^1_0(\Gamma)\bigr\}.
\]
The class $\mathcal{X}(T,\Gamma)$ consists of the fields
\begin{equation}\label{eq:streamdecomp}
 \sigma=\sigma_0+J\nabla\Phi,\qquad \Phi\in\mathcal{W}(T).
\end{equation}
Every $\Phi\in\mathcal{W}(T)$ defines a field $\sigma_0+J\nabla\Phi\in\mathcal{X}(T,\Gamma)$. Conversely, take $\sigma\in\mathcal{X}(T,\Gamma)$; then $-J(\sigma-\sigma_0)$ is distributionally curl-free. Fix $X_0\in T$ and the sub-triangles $T_\delta=X_0+(1-\delta)(T-X_0)\Subset T$ ($\delta\in(0,1)$). Mollifying $-J(\sigma-\sigma_0)$ on $T_\delta$ at scale $\varepsilon_\delta<\frac{1}{2}\dist(T_\delta,\partial T)$ and pulling back by $X\mapsto X_0+(1-\delta)(X-X_0)$ gives smooth curl-free fields $G_\delta\in C^\infty(\overline{T};\R^2)$ with $G_\delta\to-J(\sigma-\sigma_0)$ in $L^2(T;\R^2)$ as $\delta\downarrow 0$. Line integration from $X_0$ gives mean-zero potentials $\Phi_\delta\in C^\infty(\overline{T})$ with $\nabla\Phi_\delta=G_\delta$; their $H^1(T)$ limit $\Phi$ (by Poincar\'e's inequality on $T$) satisfies $\nabla\Phi=-J(\sigma-\sigma_0)$. On each Neumann ray, $(\sigma-\sigma_0)\cdot\nu=0$ implies $\partial_\tau\Phi=0$, so $\Phi$ is constant on each lateral edge; the two constants coincide, because a jump across $(0,0)$ would contribute $\int_0^\varepsilon\int_0^\varepsilon(s_1+s_2)^{-2}\dd s_1\dd s_2=\infty$ to the $H^{1/2}(\partial T)$ Gagliardo seminorm of $\Phi|_{\partial T}$. Subtracting that constant gives $\Phi=0$ on $\partial T\setminus\Gamma$. On $\Gamma$, $\partial_\tau\Phi=(\sigma-\sigma_0)\cdot\nu\in L^2(\Gamma)$ gives $\Phi|_\Gamma\in H^1(\Gamma)$, and the no-jump condition at the two base corners gives $\Phi|_\Gamma\in H^1_0(\Gamma)$.

For $\sigma=\sigma_0+J\nabla\Phi$ ($\Phi\in\mathcal{W}(T)$), we have
\begin{align}\label{eq:flowexpand}
 \int_T|\sigma|^2\dd X\dd Y+\frac{1}{\beta}\int_\Gamma(\sigma\cdot\nu)^2\dd s
 &=\int_T|\sigma_0|^2\dd X\dd Y+\frac{1}{\beta}\int_\Gamma(\sigma_0\cdot\nu)^2\dd s\notag\\
 &\quad+\int_T|\nabla\Phi|^2\dd X\dd Y+\frac{1}{\beta}\int_\Gamma(\partial_\tau\Phi)^2\dd s-\int_\Gamma Y\Phi\dd s,
\end{align}
since $2\sigma_0\cdot J\nabla\Phi=X\Phi_Y-Y\Phi_X=\diver\bigl((-Y,X)\Phi\bigr)$ integrates to $-\int_\Gamma Y\Phi\dd s$ (with $\Phi=0$ on $\partial T\setminus\Gamma$ and $\nu=(1,0)$ on $\Gamma$), while $\sigma_0\cdot\nu=-r/2$ is constant on $\Gamma$ and orthogonal in $L^2(\Gamma)$ to $\partial_\tau\Phi$.

Under the affine pullback $(X,Y)=\bigl(rx,r(mx+ay)\bigr)$ from $D_*$ to $T$ (of Jacobian $r^2 a=S$) and the scaling $\Phi(X,Y)=S\phi(x,y)$ ($\phi\in\mathcal{V}$), the moments $\int_{D_*}x^2\dd x\dd y=1/2$, $\int_{D_*}xy\dd x\dd y=0$, $\int_{D_*}y^2\dd x\dd y=1/6$, $|\Gamma|=2ra$, and~\eqref{eq:geomtri} evaluate the $\sigma_0$ terms divided by $S^2$ as
\[
 \frac{1}{S^2}\left(\int_T\frac{X^2+Y^2}{4}\dd X\dd Y+\frac{1}{\beta}\int_\Gamma\frac{r^2}{4}\dd s\right)
 =\frac{1+m^2+a^2/3}{8a}+\frac{\eta}{2\sqrt{a}}
 =\frac{a}{6}+\frac{z}{4}+\frac{\eta}{2\sqrt{a}}.
\]
Because $\Phi_X=Sr^{-1}\bigl(\phi_x-\frac{m}{a}\phi_y\bigr)$, $\Phi_Y=S(ra)^{-1}\phi_y$, and $\frac{1+m^2}{a}=a+2z$, the last three terms of~\eqref{eq:flowexpand} divided by $S^2$ equal
\[
 a\Qxs(\phi)-2m\Qxys(\phi)+(a+2z)\Qys(\phi)+\frac{\eta}{\sqrt{a}}\Qgs(\phi)-\int_{-1}^1(m+ay)\phi(1,y)\dd y,
\]
and minimization of~\eqref{eq:flowexpand} over $\mathcal{W}(T)$ via Lemma~\ref{lem:dual} establishes~\eqref{eq:dualP}--\eqref{eq:defP}. Coercivity of the quadratic part on $\mathcal{V}$, hence existence and uniqueness of the maximizer, follows from positive definiteness of $\begin{psmallmatrix}a & -m\\ -m & a+2z\end{psmallmatrix}$ (trace $2a+2z>0$, determinant $a(a+2z)-m^2=1$), $\frac{\eta}{\sqrt{a}}\Qgs(\phi)$, and Poincar\'e's inequality on $D_*$ and $(-1,1)$.
\end{proof}

\begin{proposition}\label{prop:smallangle}
Every triangle $T$ with apex angle $\theta\in(0,\pi/2]$ satisfies~\eqref{eq:triangle}, with equality if and only if $T$ is isosceles with apex angle $\theta$.
\end{proposition}

\begin{proof}
In the parametrization~\eqref{eq:Tcoords}--\eqref{eq:geomtri}, it suffices to prove $H_\beta(S,\theta)>\T_\beta(T,\Gamma)$ for all $a>t$.

On $I_{\theta,S}$ ($a=t$ and $m=0$, with altitude $r_0=\sqrt{S/t}$), the trial function $v(X,Y)=\frac{r_0^2-X^2}{4}+\frac{r_0}{2\beta}$ satisfies $B_{I_{\theta,S},\Gamma_0}(v,v)=\int_{I_{\theta,S}}v\dd X\dd Y$, and~\eqref{eq:primal} implies
\begin{equation}\label{eq:isoLB}
 \frac{H_\beta(S,\theta)}{S^2}\geq\frac{1}{S^2}\int_{I_{\theta,S}}v\dd X\dd Y=\frac{1}{8t}+\frac{\eta}{2\sqrt{t}}.
\end{equation}
Denote by $\phi_0\in\mathcal{V}$ the unique maximizer of $\mathcal{P}_{t,0}$ in~\eqref{eq:defP}, and set $\gamma_0=\int_{-1}^1 y\phi_0(1,y)\dd y$. Uniqueness and invariance of $\mathcal{P}_{t,0}$ under $\phi(x,y)\mapsto -\phi(x,-y)$ make $\phi_0$ odd in $y$ with $\Qxys(\phi_0)=0$. The Euler--Lagrange equation for $\mathcal{P}_{t,0}$ tested at $\phi_0$ (where $t+2z=1/t$) gives
\begin{equation}\label{eq:phi0energy}
 \mathcal{P}_{t,0}=t\Qxs(\phi_0)+\frac{1}{t}\Qys(\phi_0)+\frac{\eta}{\sqrt{t}}\Qgs(\phi_0)=\frac{t\gamma_0}{2}.
\end{equation}
Because $t\in(0,1]$, we deduce from~\eqref{eq:phi0energy} that
\begin{equation}\label{eq:XYbound}
 \Qxs(\phi_0)+\Qys(\phi_0)\leq\frac{\gamma_0}{2},
\end{equation}
and comparing~\eqref{eq:isoLB} with~\eqref{eq:dualP} at $(a,m)=(t,0)$ bounds $\gamma_0$:
\[
 0\leq\frac{t\gamma_0}{2}=\mathcal{P}_{t,0}=\frac{t}{6}+\frac{z}{4}+\frac{\eta}{2\sqrt{t}}-\frac{H_\beta(S,\theta)}{S^2}
 \leq\frac{t}{6}+\frac{1-t^2}{8t}-\frac{1}{8t}=\frac{t}{24},
\]
so $\gamma_0\in[0,1/12]$.

\smallskip
\noindent\emph{Case 1: $t<a\leq t+2/t$.}
Take $q_*(x,y)=x^2-y^2\in\mathcal{V}$ and test~\eqref{eq:defP} with $\phi=\phi_0+\lambda q_*$ ($\lambda\in\R$). Direct integration gives
\[
 \Qxs(q_*)=2,\qquad \Qys(q_*)=\frac{2}{3},\qquad \Qgs(q_*)=\frac{8}{3},\qquad \int_{-1}^1 q_*(1,y)\dd y=\frac{4}{3}.
\]
Since $\phi_0$ is odd and $q_*$ even in $y$, the integrals $\Qxys(\phi_0)$, $\Qxys(q_*)$, and the $\phi_0$--$q_*$ cross terms in $\Qxs$, $\Qys$, and $\Qgs$ vanish, while the cross term in $\Qxys(\phi_0+\lambda q_*)$ integrates by parts via $\phi_0|_{y=\pm x}=0$ to
\[
 \int_{D_*}\bigl((\phi_0)_x(q_*)_y+(q_*)_x(\phi_0)_y\bigr)\dd x\dd y
 =\int_{D_*}\diver\bigl((-2y,2x)\phi_0\bigr)\dd x\dd y=-2\gamma_0.
\]
At $\phi=\phi_0+\lambda q_*$, definition~\eqref{eq:defP} bounds $\mathcal{P}_{a,m}$ from below by
\begin{align*}
 \mathcal{P}_{a,m}\geq\mathcal{P}_{t,0}
 &+(a-t)\bigl[\gamma_0-\Qxs(\phi_0)-\Qys(\phi_0)\bigr]
 +\eta\bigl(t^{-1/2}-a^{-1/2}\bigr)\Qgs(\phi_0)\\
 &+4m\Bigl(\frac{1}{3}-\gamma_0\Bigr)\lambda
 -\frac{4}{3}\Bigl(2a+z+\frac{2\eta}{\sqrt{a}}\Bigr)\lambda^2.
\end{align*}
Over $\lambda\in\R$, the last two terms have maximum $\frac{m^2(1-3\gamma_0)^2}{3(2a+z+2\eta/\sqrt{a})}$. Set $\rho_0=1-3\gamma_0\in[\frac{3}{4},1]$ and $q_0=\frac{\eta}{\sqrt{a}}>0$. For $a>t$,
\begin{equation}\label{eq:triLB}
 \frac{H_\beta(S,\theta)-\T_\beta(T,\Gamma)}{S^2(a-t)}
 \geq -\frac{\rho_0}{6}
 +\frac{(a+1/t)\rho_0^2}{3(2a+z+2q_0)}
 +\frac{q_0}{2\sqrt{t}(\sqrt{a}+\sqrt{t})},
\end{equation}
as seen when we subtract~\eqref{eq:dualP} at $(a,m)$ from~\eqref{eq:dualP} at $(t,0)$, drop $\eta(t^{-1/2}-a^{-1/2})\Qgs(\phi_0)\geq 0$, and use $\gamma_0-\Qxs(\phi_0)-\Qys(\phi_0)-\frac{1}{6}\geq\frac{\gamma_0}{2}-\frac{1}{6}=-\frac{\rho_0}{6}$ (from~\eqref{eq:XYbound}), $m^2/(a-t)=a+1/t$ (from~\eqref{eq:geomtri}), and $\frac{\eta(t^{-1/2}-a^{-1/2})}{2(a-t)}=\frac{q_0}{2\sqrt{t}(\sqrt{a}+\sqrt{t})}$.

When $t<a\leq t+2/t$, both $\rho_0\geq 3/4$ and $z=\frac{1}{2t}-\frac{t}{2}$ hold, and
\[
 2\Bigl(a+\frac{1}{t}\Bigr)\rho_0\geq\frac{3}{2}\Bigl(a+\frac{1}{t}\Bigr)
 =(2a+z)+\frac{1}{2}\Bigl(t+\frac{2}{t}-a\Bigr)\geq 2a+z,
\]
while $2\rho_0\sqrt{t}(\sqrt{a}+\sqrt{t})<4a<6a\leq 3(2a+z)$ (since $\rho_0\leq 1$, $t<a$, and $z\geq 0$). From these two bounds we obtain
\[
 \frac{2(a+1/t)\rho_0}{2a+z+2q_0}+\frac{3q_0}{\rho_0\sqrt{t}(\sqrt{a}+\sqrt{t})}
 >\frac{2a+z}{2a+z+2q_0}+\frac{2q_0}{2a+z}
 >\frac{2a+z}{2a+z+2q_0}+\frac{2q_0}{2a+z+2q_0}=1,
\]
and multiplication by $\rho_0/6>0$ shows the right-hand side of~\eqref{eq:triLB} is positive.

\smallskip
\noindent\emph{Case 2: $a>t+2/t$.}
Write $\ell_1\geq\ell_2>0$ for the two Neumann side lengths of $T$, put $L=|\Gamma|=2ra$ for the base length ($L^2=4Sa$), and set $R=\ell_1/\ell_2\geq 1$. From the law of cosines and $2S=\ell_1\ell_2\sin\theta$,
\[
 R+\frac{1}{R}=\frac{\ell_1^2+\ell_2^2}{\ell_1\ell_2}
 =2\cos\theta+2a\sin\theta
 >\frac{2(1-t^2)+4(t^2+2)}{1+t^2}=2+\frac{8}{1+t^2}\geq 6,
\]
where we used $a>t+2/t$, $\cos\theta=\frac{1-t^2}{1+t^2}$, $\sin\theta=\frac{2t}{1+t^2}$, and $t\in(0,1]$. Thus $R>5$. As in~\cite[Proposition~10]{BBF}, we use a field parallel to the shorter Neumann side. In affine ray coordinates $\mathbf{X}=x\ell_1 e_1+y\ell_2 e_2$ ($x,y>0$ with $x+y<1$) along the unit side directions $e_1,e_2$ from $(0,0)$, the field $\sigma(\mathbf{X})=-y\ell_2 e_2$ belongs to $\mathcal{X}(T,\Gamma)$: its ray components $(0,-y)$ have divergence $-1$ and zero normal trace on $x=0$ and $y=0$, and on $\Gamma$ we have $\sigma\cdot\nu=-yJ_0/L$ with $J_0=\ell_1\ell_2\sin\theta=2S$. Since $\int_{\{x,y>0,\,x+y<1\}}y^2\dd x\dd y=1/12$ and $\int_0^1 y^2\dd y=1/3$, Lemma~\ref{lem:dual} implies
\[
 \frac{\T_\beta(T,\Gamma)}{S^2}\leq\frac{J_0\ell_2^2}{12S^2}+\frac{J_0^2}{3\beta LS^2}
 =\frac{1}{3R\sin\theta}+\frac{2\eta}{3\sqrt{a}}.
\]
Here $\frac{1}{3R\sin\theta}=\frac{1+t^2}{6Rt}<\frac{1}{8t}$ because $R>5>\frac{4(1+t^2)}{3}$ on $(0,1]$, while $a>t+\frac{2}{t}\geq 3t$ implies $\frac{2\eta}{3\sqrt{a}}<\frac{2\eta}{3\sqrt{3t}}<\frac{\eta}{2\sqrt{t}}$. Comparison with~\eqref{eq:isoLB} shows $\T_\beta(T,\Gamma)<H_\beta(S,\theta)$.
\end{proof}

\begin{proof}[Proof of Theorem~\ref{thm:triangle}]
Proposition~\ref{prop:intfoot} covers $\theta\in(\pi/2,\pi)$ (as every obtuse apex projects into $\Gamma$), and Proposition~\ref{prop:smallangle} covers $\theta\in(0,\pi/2]$.
\end{proof}

\section{Shape derivatives at a fixed Robin base}\label{sec:variation}

Domain variations for Robin problems are studied in~\cite[Sections~3--5]{BW} and~\cite[Section~2.1]{Sannipoli}. We adapt the fixed-base calculus of~\cite[Section~5.2]{BBF} to the mixed Robin--Neumann problem on polygonal domains; since the deformations fix the Robin base pointwise, its arclength measure does not vary.

Let $Q\subset\R^2$ be an open convex polygon with $|Q|>0$ and vertex set $\mathcal{V}(Q)$. Fix one side $\overline{\Gamma}=[P_1,P_2]$ of $Q$ with open segment $\Gamma=(P_1,P_2)$, put $\mathcal{N}=\partial Q\setminus\overline{\Gamma}$ for the remaining open Neumann sides, and let $u\in H^1(Q)$ solve~\eqref{eq:mixed} on $(Q,\Gamma)$. For $\mu\in\R$, set
\begin{equation}\label{eq:Jmu}
 J_\mu(Q)=\T_\beta(Q,\Gamma)-\mu|Q|.
\end{equation}

Fix vertex velocities $\{V_Z\}_{Z\in\mathcal{V}(Q)}\subset\R^2$ with $V_{P_1}=V_{P_2}=0$, and extend them along $\partial Q$ by affine interpolation on each side so that $V|_{\overline{\Gamma}}=0$. At each vertex $Z$, the boundary field agrees on the two sides meeting at $Z$ with the restriction of a unique affine map $A_Z:\R^2\to\R^2$, and on each open edge it has a local affine extension; a partition of unity on $\partial Q$, multiplied by a cutoff in $C_c^\infty(\R^2)$, patches these maps into a global $V\in C_c^\infty(\R^2;\R^2)$ matching the data on $\partial Q$. For $|\varepsilon|$ small, $F_\varepsilon=\Id+\varepsilon V$ is a diffeomorphism of $\R^2$ mapping $Q$ onto the convex polygon $F_\varepsilon(Q)$ with vertex set $\{Z+\varepsilon V_Z : Z\in\mathcal{V}(Q)\}$ and $F_\varepsilon|_{\overline{\Gamma}}=\Id$.

Orient $\partial Q$ counterclockwise, denote by $\tau$ and $\nu$ the unit tangent and exterior unit normal on each open side, and write $V_\tau=V\cdot\tau$, $V_\nu=V\cdot\nu$, and $u_s=\partial_\tau u$. For an oriented open edge $e=(Z_-,Z_+)\subset\mathcal{N}$ and $w\in C(\overline{e})$, set $[w]_{\partial e}=w(Z_+)-w(Z_-)$.

\subsection{Regularity and the Eulerian derivative}

\begin{lemma}\label{lem:reg}
There exist $p>2$ and $\alpha\in(0,1)$ for which $u\in W^{2,p}(Q)\hookrightarrow C^{1,\alpha}(\overline{Q})$. At every vertex $Z\in\mathcal{V}(Q)\setminus\{P_1,P_2\}$, we have $\nabla u(Z)=0$. Along each open Neumann side $e\subset\mathcal{N}$, the solution $u$ is smooth and
\begin{equation}\label{eq:uss_bound}
 |u_{ss}(x)|\leq C_Q\bigl(1+\dist(x,\partial e)^{\alpha-1}\bigr)\qquad(x\in e),
\end{equation}
so $u_{ss}\in L^q(e)$ for every $q\in[1,(1-\alpha)^{-1})$.
\end{lemma}

\begin{proof}
On a planar sector $\Sigma_\omega=\{(r\cos\vartheta,r\sin\vartheta) : r>0,\ 0<\vartheta<\omega\}$ of opening $\omega\in(0,\pi)$, any weak solution $w\in H^1(\Sigma_\omega\cap B_R)$ of $-\Delta w=f\in L^p$ with $\partial_\nu w=0$ on both bounding rays belongs to $W^{2,p}(\Sigma_\omega\cap B_{R/2})$ whenever $p\geq 2$ satisfies $2-2/p<\pi/\omega$~\cite[Chapter~4]{Grisvard},~\cite{Dauge}; the nonconstant homogeneous Neumann corner modes $r^{k\pi/\omega}\cos(k\pi\vartheta/\omega)$ for $k\geq 1$ have radial exponents strictly above $2-2/p$.

At each Neumann--Neumann corner $Z\in\mathcal{V}(Q)\setminus\{P_1,P_2\}$, $\omega<\pi$ gives $1<\pi/\omega$, so the sector theorem applies with $f=1\in L^p$ for some $p>2$. At a Robin--Neumann corner $Z\in\{P_1,P_2\}$, the exterior unit normals $\nu_R$ to $\Gamma$ and $\nu_N$ to the adjacent Neumann side are linearly independent, so $\xi\cdot\nu_R=\beta$ and $\xi\cdot\nu_N=0$ determine a unique $\xi\in\R^2$. The function $v(x)=e^{\xi\cdot(x-Z)}u(x)$ satisfies $\partial_\nu v=0$ on both rays meeting at $Z$ and solves
\[
 -\Delta v=e^{\xi\cdot(x-Z)}-2\xi\cdot\nabla v+|\xi|^2 v.
\]
The right-hand side lies in $L^2(Q)$, and $2-2/2=1<\pi/\omega$ gives $v\in H^2$ near $Z$. Sobolev embedding in $\R^2$ gives $\nabla v\in L^r_{\mathrm{loc}}$ near $Z$ for all $r<\infty$. A second application of the sector estimate with an exponent $p>2$ satisfying $2-2/p<\pi/\omega$ (such $p$ exists as $1<\pi/\omega$) shows that $v$ and $u=e^{-\xi\cdot(x-Z)}v$ lie locally in $W^{2,p}$ near $Z$. With $p>2$ equal to the smallest exponent over a finite cover of $\overline{Q}$ by corner neighborhoods and interior or open-edge balls, $u\in W^{2,p}(Q)$, and Morrey's embedding gives $u\in C^{1,\alpha}(\overline{Q})$ for $\alpha=1-2/p\in(0,1)$.

For $Z\in\mathcal{V}(Q)\setminus\{P_1,P_2\}$, the vector $\nabla u(Z)$ is orthogonal to two independent edge normals and vanishes. For the bound, each open side $e\subset\mathcal{N}$ meets its two adjacent sides at interior angles $\omega\in(0,\pi)$ and stays at positive distance from all non-incident supporting lines of $\partial Q$. There is thus $c_Q\in(0,1/2)$ depending only on $Q$ such that for every $e\subset\mathcal{N}$ and every $x_0\in e$, the disk $B(x_0,r)$ of radius $r=c_Q\dist(x_0,\partial e)>0$ meets $Q$ in one open half-disk bounded by $B(x_0,r)\cap\partial Q\subset e$. Even reflection across $e$ extends $u$ to a $C^{1,\alpha}$ weak solution $\tilde u$ of $-\Delta\tilde u=1$ on $B(x_0,r)$. The function $w_0(x)=\tilde u(x)-\tilde u(x_0)-\nabla\tilde u(x_0)\cdot(x-x_0)+\frac{1}{4}|x-x_0|^2$ is harmonic on $B(x_0,r)$ with $\norm{w_0}_{L^\infty(B(x_0,r))}\leq C_Q' r^{1+\alpha}+\frac{1}{4}r^2$, so Cauchy's derivative bound gives $|D^2 u(x_0)|\leq |D^2 w_0(x_0)|+1\leq C_Q\bigl(1+\dist(x_0,\partial e)^{\alpha-1}\bigr)$, which is~\eqref{eq:uss_bound}.
\end{proof}

The next result adapts~\cite[Lemmas~14 and~15]{BBF} to the mixed Robin--Neumann setting.

\begin{proposition}\label{prop:eulerian}
Under $F_\varepsilon=\Id+\varepsilon V$, the pullback $\widetilde u_\varepsilon=u_{F_\varepsilon(Q),\Gamma}\circ F_\varepsilon$ defines a $C^2$ curve $\varepsilon\mapsto\widetilde u_\varepsilon\in H^1(Q)$ near $\varepsilon=0$. Write $\dot u=\left.\frac{\dd}{\dd\varepsilon}\right|_{\varepsilon=0}\widetilde u_\varepsilon\in H^1(Q)$ and $\psi=\dot u-V\cdot\nabla u$. Then $\psi\in H^1(Q)$ satisfies
\begin{equation}\label{eq:psieq}
 B_{Q,\Gamma}(\psi,\varphi)=\sum_{e\subset\mathcal{N}}\int_e\bigl[V_\nu+(V_\nu u_s)_s\bigr]\varphi\dd s
 \qquad\text{for all }\varphi\in H^1(Q),
\end{equation}
and $B_{Q,\Gamma}(\psi,\psi)>0$ whenever $V_Z\neq 0$ for at least one $Z\in\mathcal{V}(Q)\setminus\{P_1,P_2\}$.
\end{proposition}

\begin{proof}
The pullback of~\eqref{eq:weak} from $(F_\varepsilon(Q),\Gamma)$ characterizes $\widetilde u_\varepsilon\in H^1(Q)$ on $Q$ by $B_\varepsilon(\widetilde u_\varepsilon,w)=\ell_\varepsilon(w)$ for all $w\in H^1(Q)$, where
\[
 B_\varepsilon(v,w)=\int_Q(M_\varepsilon\nabla v)\cdot\nabla w\dd x+\beta\int_\Gamma vw\dd s,\qquad
 \ell_\varepsilon(w)=\int_Q j_\varepsilon w\dd x,
\]
with $j_\varepsilon=\det DF_\varepsilon$ and $M_\varepsilon=j_\varepsilon DF_\varepsilon^{-1}DF_\varepsilon^{-\top}$. The boundary term $\beta\int_\Gamma vw\dd s$ is independent of $\varepsilon$ because $F_\varepsilon|_{\overline{\Gamma}}=\Id$. Smoothness of $\varepsilon\mapsto(j_\varepsilon,M_\varepsilon)$ in $L^\infty(Q)$ and uniform coercivity of $B_\varepsilon$ near $\varepsilon=0$ imply $\widetilde u_\varepsilon\in C^2((-\varepsilon_0,\varepsilon_0);H^1(Q))$ by the Neumann-series argument of Lemma~\ref{lem:pullback}. Differentiation of $B_\varepsilon(\widetilde u_\varepsilon,\varphi)=\ell_\varepsilon(\varphi)$ at $\varepsilon=0$ with $j_0'=\diver V$ and $M_0'=(\diver V)\Id-DV-DV^\top$ ($(DV)_{ij}=\partial_j V_i$) gives
\begin{equation}\label{eq:material}
 B_{Q,\Gamma}(\dot u,\varphi)=\int_Q(\diver V)\varphi\dd x
 -\int_Q\bigl[(\diver V)\Id-DV-DV^\top\bigr]\nabla u\cdot\nabla\varphi\dd x
\end{equation}
for every $\varphi\in H^1(Q)$.

Both $V\cdot\nabla u$ and $\psi=\dot u-V\cdot\nabla u$ belong to $H^1(Q)$, since $u\in W^{2,p}(Q)$ by Lemma~\ref{lem:reg}. We subtract $B_{Q,\Gamma}(V\cdot\nabla u,\varphi)$ from~\eqref{eq:material} and use $V|_\Gamma=0$ along with $\nabla(V\cdot\nabla u)=DV^\top\nabla u+(D^2 u)V$ to obtain
\begin{equation}\label{eq:psiW}
 B_{Q,\Gamma}(\psi,\varphi)=\int_Q(\diver V)\varphi\dd x+\int_Q W\cdot\nabla\varphi\dd x,\qquad
 W=(DV)\nabla u-(\diver V)\nabla u-(D^2 u)V.
\end{equation}
In $\mathcal{D}'(Q)$, $\diver W=-(\diver V)\Delta u=\diver V$: expanding with $-\Delta u=1$ cancels $\nabla(\diver V)\cdot\nabla u$ and the $DV$--$D^2 u$ contractions, while $-V\cdot\nabla(\Delta u)=0$. The normal trace of $W$ on the open sides of $Q$ is
\[
 W\cdot\nu=\begin{cases}
 V_\nu+(V_\nu u_s)_s & \text{on each open edge }e\subset\mathcal{N},\\[3pt]
 0 & \text{on }\Gamma.
 \end{cases}
\]
On each open edge $e\subset\mathcal{N}$ this follows from $\nabla u=u_s\tau$, $(D^2 u)\nu\cdot\tau=\partial_s(\partial_\nu u)=0$, $(D^2 u)\nu\cdot\nu=\Delta u-u_{ss}=-1-u_{ss}$, and $\nu\cdot(DV)\tau=\nu\cdot\partial_s V=(V_\nu)_s$ (as $\nu$ is constant on $e$). Along $\Gamma$, both $V$ and $(DV)\tau=\partial_s V$ vanish, so $\diver V=\nu\cdot(DV)\nu$ and $W\cdot\nu=0$.

Take $\varphi\in C^\infty(\overline{Q})$ and integrate $\int(W\cdot\nabla\varphi+(\diver V)\varphi)\dd x$ by parts on $Q\setminus\bigcup_{Z\in\mathcal{V}(Q)}\overline{B(Z,r)}$. Since $D^2 u\in L^p(Q)$ with $p>2$ and all remaining terms in $W$ are bounded, Fubini's theorem and H\"older's inequality on dyadic annuli $\{r<|x-Z|<2r\}$ select radii $r_k\downarrow 0$ with $\int_{\partial B(Z,r_k)\cap Q}|D^2 u|\dd s\leq C r_k^{1-2/p}\norm{D^2 u}_{L^p(Q)}\to 0$, and~\eqref{eq:psieq} follows for $\varphi\in C^\infty(\overline{Q})$ as $r_k\downarrow 0$. By Lemma~\ref{lem:reg}, the sum $V_\nu+(V_\nu u_s)_s$ lies in $L^q(e)$ for some $q>1$. Continuity of the trace $H^1(Q)\to L^{q'}(\partial Q)$ ($q'=q/(q-1)<\infty$) and density of $C^\infty(\overline{Q})$ in $H^1(Q)$ extend~\eqref{eq:psieq} to all $\varphi\in H^1(Q)$.

Suppose $B_{Q,\Gamma}(\psi,\psi)=0$. Inequality~\eqref{eq:poincare} implies $\psi=0$ in $Q$, and testing~\eqref{eq:psieq} on each open edge $e=(Z_-,Z_+)\subset\mathcal{N}$ shows that $(V_\nu u_s)_s=-V_\nu$ on $e$. At $Z_\pm$, the continuous product $V_\nu u_s$ is zero (either $Z_\pm\in\{P_1,P_2\}$ where $V=0$, or $Z_\pm\in\mathcal{V}(Q)\setminus\{P_1,P_2\}$ where $\nabla u=0$ by Lemma~\ref{lem:reg}), so $\int_e V_\nu\dd s=-[V_\nu u_s]_{\partial e}=0$. If the affine function $V_\nu$ were nonzero on $e$, it would vanish only at the midpoint $x_*\in e$ and keep a strict sign on $(Z_-,x_*)$, impossible since $\int_{Z_-}^{x_*}V_\nu\dd s=(V_\nu u_s)(Z_-)-(V_\nu u_s)(x_*)=0$. Thus $V_\nu=0$ on every $e\subset\mathcal{N}$, and linear independence of the two incident edge normals at each $Z\in\mathcal{V}(Q)\setminus\{P_1,P_2\}$ implies $V_Z=0$.
\end{proof}

\subsection{Second variation}

\begin{theorem}\label{thm:hess}
Put $f_e=2u-u_s^2-\mu$ on each open Neumann side $e\subset\mathcal{N}$, and let $\psi\in H^1(Q)$ be as in Proposition~\ref{prop:eulerian}. At $\varepsilon=0$,
\begin{equation}\label{eq:first}
 J_\mu'[V]=\sum_{e\subset\mathcal{N}}\int_e f_e V_\nu\dd s
\end{equation}
and
\begin{equation}\label{eq:second}
 J_\mu''[V,V]=2B_{Q,\Gamma}(\psi,\psi)
 +\sum_{e\subset\mathcal{N}}\bigl[f_e V_\tau V_\nu\bigr]_{\partial e}
 -2\sum_{e\subset\mathcal{N}}\int_e f_e V_\tau(V_\nu)_s\dd s.
\end{equation}
\end{theorem}

\begin{proof}
We use the distributed expressions of the shape derivatives in~\cite[Lemma~16]{BBF}; for variational and nonsmooth formulations see~\cite{BFL,HP,LNP,LNP2,Laurain}. By~\eqref{eq:primal}, $J_\mu(F_\varepsilon(Q))$ equals
\[
 J_\mu(F_\varepsilon(Q))=2\ell_\varepsilon(\widetilde u_\varepsilon)-B_\varepsilon(\widetilde u_\varepsilon,\widetilde u_\varepsilon)-\mu\int_Q j_\varepsilon\dd x.
\]
At $\varepsilon=0$, the $\varepsilon$-derivatives hitting $\widetilde u_\varepsilon$ cancel by $B_0(u,\dot u)=\ell_0(\dot u)$, and
\begin{equation}\label{eq:firststress}
 J_\mu'[V]=\int_Q\Bigl[\bigl(2u-|\nabla u|^2-\mu\bigr)\diver V+2\nabla u\cdot(DV)\nabla u\Bigr]\dd x
 =\int_Q\mathsf{S}:DV\dd x,
\end{equation}
where $A:B=\sum_{i,j}A_{ij}B_{ij}$ and $\mathsf{S}=\bigl(2u-|\nabla u|^2-\mu\bigr)\Id+2\,\nabla u\otimes\nabla u$. The tensor $\mathsf{S}$ belongs to $W^{1,p}(Q;\R^{2\times 2})$ and satisfies $\diver\mathsf{S}=2(1+\Delta u)\nabla u=0$ a.e.~in $Q$, since $u\in W^{2,p}(Q)$ ($p>2$) solves $-\Delta u=1$. Along each $e\subset\mathcal{N}$ we have $\partial_\nu u=0$ and $\mathsf{S}\nu=f_e\nu$, while $V|_\Gamma=0$, and integration by parts in~\eqref{eq:firststress} establishes~\eqref{eq:first}.

At small $\varepsilon$, the deformed polygon $Q_\varepsilon=F_\varepsilon(Q)$ moves under the Eulerian field $V_\varepsilon=V\circ F_\varepsilon^{-1}$, so~\eqref{eq:firststress} on $Q_\varepsilon$ pulled back to $Q$ reads
\[
 \frac{\dd}{\dd\varepsilon}J_\mu(F_\varepsilon(Q))
 =\int_Q j_\varepsilon\,\bigl(\mathsf{S}_{Q_\varepsilon}\circ F_\varepsilon\bigr):\bigl((DV_\varepsilon)\circ F_\varepsilon\bigr)\dd x.
\]
Here $\left.\frac{\dd}{\dd\varepsilon}\right|_{\varepsilon=0}\bigl((DV_\varepsilon)\circ F_\varepsilon\bigr)=\left.\frac{\dd}{\dd\varepsilon}\right|_{\varepsilon=0}\bigl((DV)DF_\varepsilon^{-1}\bigr)=-(DV)^2$, and $\nabla(u_{Q_\varepsilon})\circ F_\varepsilon=DF_\varepsilon^{-\top}\nabla\widetilde u_\varepsilon$ has $\varepsilon$-derivative $\nabla\dot u-DV^\top\nabla u=\nabla\psi+(D^2 u)V$ at $\varepsilon=0$. Thus $\mathsf{S}_{Q_\varepsilon}\circ F_\varepsilon$ has $L^1(Q)$-derivative $\mathsf{S}_u'[\psi]+(V\cdot\nabla)\mathsf{S}$ at $\varepsilon=0$, where
\[
 \mathsf{S}_u'[\psi]=2\bigl(\psi-\nabla u\cdot\nabla\psi\bigr)\Id+2\bigl(\nabla u\otimes\nabla\psi+\nabla\psi\otimes\nabla u\bigr),
\]
and differentiating the integral above at $\varepsilon=0$ (with $j_0'=\diver V$) shows
\begin{equation}\label{eq:secondstress}
 J_\mu''[V,V]=\int_Q\mathsf{S}_u'[\psi]:DV\dd x
 +\int_Q\Bigl[\bigl((V\cdot\nabla)\mathsf{S}\bigr):DV+\mathsf{S}:\bigl((\diver V)DV-(DV)^2\bigr)\Bigr]\dd x.
\end{equation}

Comparison with~\eqref{eq:material} at $\varphi=\psi$ identifies the first integral in~\eqref{eq:secondstress} as $2B_{Q,\Gamma}(\dot u,\psi)$. Substitute $\dot u=\psi+V\cdot\nabla u$ and test~\eqref{eq:psieq} against $\varphi=V\cdot\nabla u$ (which equals $V_\tau u_s$ on $\mathcal{N}$ and $0$ on $\Gamma$):
\begin{equation}\label{eq:Bdotpsi}
 2B_{Q,\Gamma}(\dot u,\psi)=2B_{Q,\Gamma}(\psi,\psi)
 +2\sum_{e\subset\mathcal{N}}\int_e\bigl[V_\nu+(V_\nu u_s)_s\bigr]V_\tau u_s\dd s.
\end{equation}
The second integrand in~\eqref{eq:secondstress} is an exact divergence:
\[
 \bigl((V\cdot\nabla)\mathsf{S}\bigr):DV+\mathsf{S}:\bigl((\diver V)DV-(DV)^2\bigr)
 =\diver\bigl((\mathsf{S}:DV)V-\mathsf{S}(V\cdot\nabla)V\bigr),
\]
by $\diver\bigl((\mathsf{S}:DV)V\bigr)=((V\cdot\nabla)\mathsf{S}):DV+\mathsf{S}:((V\cdot\nabla)DV)+(\diver V)(\mathsf{S}:DV)$, $D\bigl((V\cdot\nabla)V\bigr)=(V\cdot\nabla)DV+(DV)^2$, symmetry of $\mathsf{S}$, and $\diver\mathsf{S}=0$. The divergence theorem, combined with $(V\cdot\nabla)V=(DV)V$ and $V|_\Gamma=0$, reduces the second integral in~\eqref{eq:secondstress} to $\sum_{e\subset\mathcal{N}}\int_e\bigl[(\mathsf{S}:DV)V_\nu-(\mathsf{S}\nu)\cdot(DV)V\bigr]\dd s$. Expand $DV$ on each $e\subset\mathcal{N}$ in the constant orthonormal frame $(\tau,\nu)$, where $\mathsf{S}\nu=f_e\nu$ and $\mathsf{S}\tau=(f_e+2u_s^2)\tau$:
\[
 (\mathsf{S}:DV)V_\nu-(\mathsf{S}\nu)\cdot(DV)V
 =(\mathsf{S}\tau\cdot\partial_s V)V_\nu-f_e(\nu\cdot\partial_s V)V_\tau
 =(f_e+2u_s^2)V_\nu(V_\tau)_s-f_e V_\tau(V_\nu)_s.
\]
We add this sum over $e\subset\mathcal{N}$ to~\eqref{eq:Bdotpsi} and use $f_e'=2u_s-2u_s u_{ss}$ along $e$ to simplify the combined integrand on $e$ to
\[
 2\bigl[V_\nu+(V_\nu u_s)_s\bigr]V_\tau u_s+(f_e+2u_s^2)V_\nu(V_\tau)_s-f_e V_\tau(V_\nu)_s
 =\partial_s\bigl[(f_e+2u_s^2)V_\tau V_\nu\bigr]-2f_e V_\tau(V_\nu)_s,
\]
where each term belongs to $L^1(e)$ by Lemma~\ref{lem:reg}. The product $u_s^2 V_\tau V_\nu$ vanishes at both endpoints of every $e=(Z_-,Z_+)\subset\mathcal{N}$ ($V=0$ at $P_1,P_2$, and $u_s=0$ at the remaining vertices by Lemma~\ref{lem:reg}), and integration over $e$ establishes~\eqref{eq:second}.
\end{proof}
\section{Comparison over convex polygonal caps}\label{sec:caps}

We adapt to a Robin base the class of convex polygonal caps from~\cite[Definition~4 and Section~2.2]{BBF}, the trial fluxes from~\cite[Proposition~10]{BBF}, the compactness argument from~\cite[Lemma~19]{BBF}, and the second-variation argument from~\cite[Section~5.4, Proposition~21 and Theorem~22]{BBF}. The comparison is with the isosceles triangle of equal area and apex angle.

\subsection{Convex polygonal caps}

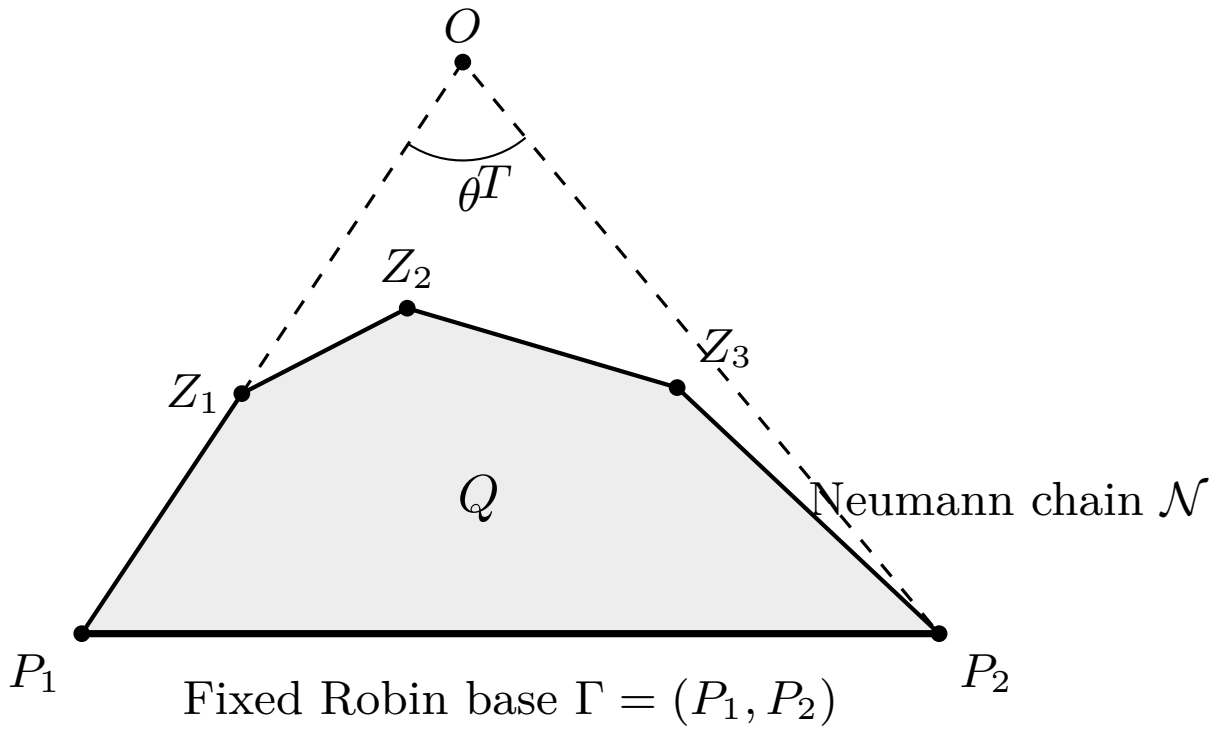
\begin{figure}[ht]
\centering
\begin{tikzpicture}[scale=1.05]
  \coordinate (O) at (2.4, 3.6);
  \coordinate (P1) at (0, 0);
  \coordinate (P2) at (5.4, 0);
  \coordinate (Z1) at ($(P1)!0.42!(O)$);
  \coordinate (Z2) at (2.05, 2.05);
  \coordinate (Z3) at (3.75, 1.55);

  \fill[gray!14] (P1) -- (P2) -- (Z3) -- (Z2) -- (Z1) -- cycle;
  \draw[dashed, line width=0.6pt] (Z1) -- (O) -- (P2);
  \draw[line width=1.35pt] (P1) -- (P2) node[midway, below=4pt, font=\footnotesize] {Fixed Robin base $\Gamma=(P_1,P_2)$};
  \draw[line width=0.8pt] (P1) -- (Z1) -- (Z2) -- (Z3) -- (P2);

  \draw pic[draw, angle radius=6.5mm, "$\theta$", angle eccentricity=1.35, font=\footnotesize] {angle = P1--O--P2};

  \foreach \pt/\pos/\lbl in {O/above/$O$, P1/below left/$P_1$, P2/below right/$P_2$, Z1/left/$Z_1$, Z2/above/$Z_2$, Z3/above right/$Z_3$}
    \fill (\pt) circle (1.5pt) node[\pos, font=\footnotesize] {\lbl};

  \node[font=\small] at (2.5, 0.85) {$Q$};
  \node[font=\footnotesize] at (2.6, 2.85) {$T$};
  \node[font=\footnotesize, right] at (4.45, 0.85) {Neumann chain $\mathcal{N}$};
\end{tikzpicture}
\caption{A convex polygonal cap $Q$ in $T=\triangle(P_1,O,P_2)$, with a lateral contact vertex $Z_1\in(P_1,O)$ and interior free vertices $Z_2,Z_3\in T$.}\label{fig:cap}
\end{figure}

\begin{definition}\label{def:cap}
In a triangle $T=\triangle(P_1,O,P_2)$ of apex angle $\theta=\angle P_1 O P_2\in(0,\pi)$ and base $\overline{\Gamma}=[P_1,P_2]$ ($\Gamma=(P_1,P_2)$), a \emph{convex polygonal cap} is an open convex polygon $Q$ of area $|Q|>0$ with $\overline{Q}\subseteq\overline{T}$ and $\overline{\Gamma}\subseteq\partial Q$ (Figure~\ref{fig:cap}). The Robin condition ($\beta>0$) holds on $\Gamma$, homogeneous Neumann data on $\partial Q\setminus\overline{\Gamma}$.
\end{definition}

\begin{theorem}\label{thm:cap}
Let $Q$ be a convex polygonal cap in $T=\triangle(P_1,O,P_2)$ of apex angle $\theta\in(0,\pi)$, and let $\beta>0$. Then
\begin{equation}\label{eq:cap}
 \T_\beta(Q,\Gamma)\leq H_\beta(|Q|,\theta),
\end{equation}
with equality if and only if $Q=T$ and $|OP_1|=|OP_2|$.
\end{theorem}

\subsection{Flux bounds and continuity}

Trial fluxes in $\mathcal{X}(Q,\Gamma)$ control $\T_\beta(Q,\Gamma)$ through the bulk energy and the normal flux on the Robin base, uniformly in $\#\mathcal{V}(Q)$ across the degenerate regimes $\theta\downarrow 0$, $\theta\uparrow\pi$, and $\max(|OP_1|,|OP_2|)\to\infty$.

\begin{lemma}\label{lem:capflux}
For any convex polygonal cap $Q$ of area $S=|Q|$ in $T=\triangle(P_1,O,P_2)$ with apex angle $\theta\in(0,\pi)$, lateral side lengths $\ell_1\geq\ell_2>0$ at $O$, and base length $L=|P_1 P_2|$,
\begin{equation}\label{eq:capgeom}
 S\leq\frac{1}{2}\ell_1\ell_2\sin\theta,\qquad L^2\geq 4S\tan\frac{\theta}{2},
\end{equation}
and
\begin{equation}\label{eq:capflux}
 \T_\beta(Q,\Gamma)\leq\frac{4S^3}{3\ell_1^2\sin^2\theta}+\frac{2S^2}{\beta L}.
\end{equation}
When both base angles of $T$ are acute (as holds for $\theta\geq\pi/2$),
\begin{equation}\label{eq:verticalcap}
 \T_\beta(Q,\Gamma)\leq\frac{4S^3}{3L^2}+\frac{2S^2}{\beta L}.
\end{equation}
For fixed $c_*>0$, any sequence of convex polygonal caps with $|Q|=c_*\theta$ has $\T_\beta(Q,\Gamma)\to 0$ if $\theta\downarrow 0$, if $\theta\uparrow\pi$, or if $\theta$ remains in a compact subset of $(0,\pi)$ while $\ell_1\to\infty$.
\end{lemma}

\begin{proof}
Since $Q\subseteq T$, $S\leq|T|=\frac{1}{2}\ell_1\ell_2\sin\theta$, while the law of cosines gives $L^2=(\ell_1-\ell_2)^2+2\ell_1\ell_2(1-\cos\theta)\geq 4S\frac{1-\cos\theta}{\sin\theta}=4S\tan(\theta/2)$, i.e.~\eqref{eq:capgeom}.

In affine ray coordinates $\mathbf{X}=O+x\ell_1 e_1+y\ell_2 e_2$ along the unit side vectors $e_1,e_2$ from $O$ ($\ell_1\geq\ell_2$ and $e_1\cdot e_2=\cos\theta$), the triangle $\overline{T}=\{x,y\geq 0,\ x+y\leq 1\}$ has Jacobian $J_0=\ell_1\ell_2\sin\theta$. Convexity of $Q$ and $\overline{\Gamma}=\{x+y=1,\ 0\leq x\leq 1\}\subseteq\partial Q$ express $\overline{Q}$ as
\[
 \overline{Q}=\bigl\{(x,y) : 0\leq x\leq 1,\ \ell(x)\leq y\leq 1-x\bigr\}
\]
for a convex piecewise-affine $\ell:[0,1]\to\R$ with $0\leq\ell(x)\leq 1-x$. Set $h(x)=1-x-\ell(x)\geq 0$ (possibly $h(0)>0$). Concavity of $h$ on $[0,1]$ and $\int_0^1 h(x)\dd x=S/J_0$ give $h_{\max}:=\max_{[0,1]}h\leq 2S/J_0$: the triangle spanned by $(0,0)$, $(1,0)$, and a maximizer of $h$ lies under its graph and has area $h_{\max}/2\leq\int_0^1 h\dd x$. Test Lemma~\ref{lem:dual} with
\[
 \sigma(\mathbf{X})=\ell_2\bigl(\ell(x)-y\bigr)e_2.
\]
Its ray components $(0,\ell(x)-y)$ have divergence $-1$ and zero normal trace along $y=\ell(x)$ and on vertical segments of $x=0$, parallel to $e_2$; on $x+y=1$ the exterior normal component of $\ell_2 e_2$ equals $J_0/L$ and $\sigma\cdot\nu=-J_0 h(x)/L$. Integrating $(\ell(x)-y)^2$ over $y\in(\ell(x),1-x)$ with $h\leq 2S/J_0$ and $J_0/\ell_2=\ell_1\sin\theta$ gives
\begin{align*}
 \T_\beta(Q,\Gamma)
 &\leq\frac{J_0\ell_2^2}{3}\int_0^1 h(x)^3\dd x+\frac{J_0^2}{\beta L}\int_0^1 h(x)^2\dd x\\
 &\leq\frac{J_0\ell_2^2}{3}\Bigl(\frac{2S}{J_0}\Bigr)^2\frac{S}{J_0}+\frac{J_0^2}{\beta L}\Bigl(\frac{2S}{J_0}\Bigr)\frac{S}{J_0}
 =\frac{4S^3}{3\ell_1^2\sin^2\theta}+\frac{2S^2}{\beta L}.
\end{align*}

If both base angles of $T$ are acute, $O$ projects orthogonally into $\Gamma$. Orthonormal coordinates $(x,y)$ with $\Gamma=(0,L)\times\{0\}$ and $T\subset\{y>0\}$ represent $\overline{Q}=\{0\leq x\leq L,\ 0\leq y\leq H(x)\}$ for a concave $H:[0,L]\to[0,\infty)$ with $H(0)=H(L)=0$, $\int_0^L H\dd x=S$, and $\max_{[0,L]}H\leq 2S/L$. Since $\sigma(x,y)=\bigl(0,H(x)-y\bigr)\in\mathcal{X}(Q,\Gamma)$ satisfies $\sigma\cdot\nu=-H(x)$ on $\Gamma$, Lemma~\ref{lem:dual} gives~\eqref{eq:verticalcap}:
\[
 \T_\beta(Q,\Gamma)\leq\frac{1}{3}\int_0^L H(x)^3\dd x+\frac{1}{\beta}\int_0^L H(x)^2\dd x
 \leq\frac{4S^3}{3L^2}+\frac{2S^2}{\beta L}.
\]

For $S=c_*\theta$, $\ell_1^2\sin\theta\geq\ell_1\ell_2\sin\theta\geq 2S$, and~\eqref{eq:capgeom}--\eqref{eq:capflux} bound $\T_\beta(Q,\Gamma)$ by $\frac{2S^2}{3\sin\theta}+\frac{S^{3/2}}{\beta\sqrt{\tan(\theta/2)}}=O(\theta)\to 0$ as $\theta\downarrow 0$. If $\theta\in K\Subset(0,\pi)$ and $\ell_1\to\infty$, then $S$ stays bounded while $L^2=(\ell_2-\ell_1\cos\theta)^2+\ell_1^2\sin^2\theta\geq\ell_1^2\sin^2\theta\to\infty$, so the right-hand side vanishes. As $\theta\uparrow\pi$, $S=c_*\theta$ stays bounded while $L\geq 2\sqrt{S\tan(\theta/2)}\to\infty$, and~\eqref{eq:verticalcap} gives $\T_\beta(Q,\Gamma)\to 0$.
\end{proof}

\begin{lemma}\label{lem:continuity}
Let $\{Q_j\}$ be bounded open convex sets in a common open half-plane $\mathcal{H}\subset\R^2$ such that $\overline{Q}_j\to\overline{Q}$ in the Hausdorff metric for an open convex set $Q\subset\mathcal{H}$ with $|Q|>0$. Assume $\Gamma_j\subset\partial\mathcal{H}$ is a full side of $Q_j$ converging to a nondegenerate side $\Gamma\subset\partial\mathcal{H}$ of $Q$, and $\beta_j\to\beta>0$. Then $\lim_{j\to\infty}\T_{\beta_j}(Q_j,\Gamma_j)=\T_\beta(Q,\Gamma)$.
\end{lemma}

\begin{proof}
Similarities of $\mathcal{H}$ converging to $\Id$ map $\Gamma_j$ onto $\Gamma$ and rescale $\T_{\beta_j}$ and $\beta_j$ by factors tending to $1$ (Lemma~\ref{lem:scale}\textup{(iii)}), so we may assume $\Gamma_j=\Gamma$ for all $j$.

Pick a closed disk $\overline{B(x_0,2\rho)}\subset Q$ ($\rho>0$) and a large disk $E\supset\bigcup_j Q_j$. Convex Hausdorff convergence gives $\overline{B(x_0,\rho)}\subset Q_j$ for large $j$ and a uniform cone condition around $x_0$; the $Q_j$ admit extension operators $\mathcal{E}_j:H^1(Q_j)\to H^1(E)$ with $\sup_j\norm{\mathcal{E}_j}<\infty$~\cite[Proposition~3.7.2]{HP} and satisfy $\mathbf{1}_{Q_j}\to\mathbf{1}_Q$ a.e.~in $E$ (since $|\partial Q|=0$).

Inequality~\eqref{eq:poincare} holds on $(Q_j,\Gamma)$ with a uniform constant $C$: otherwise a sequence $w_j\in H^1(Q_j)$ with $\norm{w_j}_{L^2(Q_j)}=1$ and $\norm{\nabla w_j}_{L^2(Q_j)}+\norm{w_j}_{L^2(\Gamma)}\to 0$ has a subsequence of $\{\mathcal{E}_j w_j\}$ converging in $L^2(E)$ and weakly in $H^1(E)$ to $w\in H^1(E)$ with $\norm{w}_{L^2(Q)}=1$ and $\nabla w=0$ in $Q$. Continuity of the trace $H^1(E\cap\mathcal{H})\to L^2(\Gamma)$ and $w_j|_\Gamma\to 0$ then give $w|_Q=0$, a contradiction.

Uniform coercivity, $\sup_j|Q_j|<\infty$, and $\inf_j\beta_j>0$ give $\sup_j\norm{u_j}_{H^1(Q_j)}<\infty$ for the solutions $u_j\in H^1(Q_j)$ of~\eqref{eq:weak} on $(Q_j,\Gamma)$ at $\beta_j$. Extract a subsequence realizing $\limsup_{j\to\infty}\T_{\beta_j}(Q_j,\Gamma)$ with $\mathcal{E}_j u_j\to u$ in $L^2(E)$ and weakly in $H^1(E)$. Then $\int_{Q_j}u_j\dd x\to\int_Q u\dd x$, and every $Q'\Subset Q$ lies in $Q_j$ for large $j$ with $\int_{Q'}|\nabla u|^2\dd x\leq\liminf_{j\to\infty}\int_{Q_j}|\nabla u_j|^2\dd x$. Weak lower semicontinuity of the $L^2(\Gamma)$ trace norm and $\beta_j\to\beta$ give, as $Q'\Subset Q$ exhausts $Q$,
\begin{align*}
 \limsup_{j\to\infty}\T_{\beta_j}(Q_j,\Gamma)
 &=\limsup_{j\to\infty}\left(2\int_{Q_j}u_j\dd x-\int_{Q_j}|\nabla u_j|^2\dd x-\beta_j\int_\Gamma u_j^2\dd s\right)\\
 &\leq 2\int_Q u\dd x-B_{Q,\Gamma}(u,u)\leq\T_\beta(Q,\Gamma).
\end{align*}
Conversely, let $\widetilde u_Q\in H^1(E)$ extend the solution $u_Q\in H^1(Q)$ of $(Q,\Gamma)$. Testing~\eqref{eq:primal} on $(Q_j,\Gamma)$ with $\widetilde u_Q|_{Q_j}$ and dominated convergence on $E$ give $\liminf_{j\to\infty}\T_{\beta_j}(Q_j,\Gamma)\geq\T_\beta(Q,\Gamma)$.
\end{proof}

\subsection{Excluding nontriangular maximizers}

Fix $c_*>0$ and an integer $N\geq 3$. We maximize $\mathcal{D}$ below over cap--triangle pairs with at most $N$ vertices under the area--angle constraint $|Q|=c_*\theta$. At a constrained local maximizer the second variation of $\mathcal{D}$ is nonpositive, while for a nontriangular cap a tangent direction gives a positive value.

For pairs $(Q,T)$ with $T=\triangle(P_1,O,P_2)$ of apex angle $\theta\in(0,\pi)$ and $Q$ a convex polygonal cap in $T$, $\#\mathcal{V}(Q)\leq N$, subject to
\begin{equation}\label{eq:Gconstraint}
 G(Q,T)=|Q|-c_*\theta=0,
\end{equation}
write $F(\theta)=F_{\beta,2\pi c_*}(\theta)=H_\beta(c_*\theta,\theta)$ and
\begin{equation}\label{eq:Dfunc}
 \mathcal{D}(Q,T)=\T_\beta(Q,\Gamma)-F(\theta).
\end{equation}

\begin{proposition}\label{prop:notriangle}
For $N\geq 4$ and $c_*>0$, if $(Q,T)$ locally maximizes $\mathcal{D}$ among cap--triangle pairs with $\#\mathcal{V}(Q)\leq N$ satisfying $G(Q,T)=0$, then $Q$ is a triangle.
\end{proposition}

\begin{proof}
Let $(Q,T)$ be a constrained local maximizer with $Q$ not a triangle. After omitting collinear vertices from $\partial Q$, the free corners along $\partial Q\setminus\overline{\Gamma}$ are $Z_1,\dots,Z_m$ in order from $P_1$ to $P_2$, with $m\geq 2$, $m+2\leq N$, and interior angles in $(0,\pi)$. Convexity and $Q\neq T$ give $O\notin\{Z_1,\dots,Z_m\}$, and $\#\bigl(\{Z_1,\dots,Z_m\}\cap(P_i,O)\bigr)\leq 1$ for $i=1,2$, since two corners on $(P_i,O)$ would create a straight interior angle $\pi$ at the one nearer $P_i$.

\smallskip
\noindent\emph{Step 1.}
Nearby admissible pairs $(Q',T')$ keeping $[P_1,P_2]$ fixed are parameterized by $(Z_1',\dots,Z_m')\in\mathcal{U}$, a small open neighborhood of $(Z_1,\dots,Z_m)$ in $(\R^2)^m$:
\begin{itemize}[leftmargin=1.5em, itemsep=2pt]
\item If all $Z_j$ lie in $T$, hold $T'=T$ (and $\theta'=\theta$) fixed while the $Z_j'$ vary in $\mathcal{U}$.
\item If one lateral contact occurs, say $Z_1\in(P_1,O)$ and $Z_2,\dots,Z_m\in T$, take the first lateral ray of $T'$ along $P_1+\R_+(Z_1'-P_1)$ and rotate the second lateral ray $P_2+\R_+(O-P_2)$ about $P_2$ by the signed angle $\delta\varphi=\arg(Z_1'-P_1)-\arg(Z_1-P_1)$, so that the apex $O'$ keeps $\theta'=\theta$ and $Z_2',\dots,Z_m'\in T'$.
\item If two lateral contacts $C_1=Z_1\in(P_1,O)$ and $C_2=Z_m\in(P_2,O)$ occur, take the lateral rays of $T'$ along $P_1+\R_+(C_1'-P_1)$ and $P_2+\R_+(C_2'-P_2)$. Their intersection $O'$ varies smoothly on $\mathcal{U}$, all remaining corners stay in $T'$, and $\theta(C_1',C_2')=\pm\bigl(\arg(C_1'-P_1)-\arg(C_2'-P_2)\bigr)+\mathrm{const}$ locally.
\end{itemize}
Strict convexity ($0<\text{interior angles}<\pi$) and $\#\mathcal{V}(Q')=m+2\leq N$ persist on $\mathcal{U}$. In the two-contact case, $\nabla^2\theta$ on $(\R^2)^m$ is block diagonal with nonzero $2\times 2$ blocks only at $C_1$ and $C_2$: since $z\mapsto\arg(z-P_i)$ is harmonic on $\R^2\setminus\{P_i\}$, both $\nabla_{C_1}^2\theta$ and $\nabla_{C_2}^2\theta$ are symmetric and trace-free, while $\nabla_{C_i}\theta$ is parallel to the exterior normal of $[P_i,O]$.

\smallskip
\noindent\emph{Step 2.}
We show $DG(Z_1,\dots,Z_m)\neq 0$. From $2|Q|=\sum_i\det(W_i,W_{i+1})$ over the counterclockwise vertex cycle $\{W_i\}$, a free corner $Z$ with neighbors $Z_-,Z_+$ has $\nabla_Z|Q|\neq 0$ orthogonal to $Z_+-Z_-$. If $\theta$ is constant on $\mathcal{U}$, or some $Z_j$ lies in $T$ (where $\nabla_{Z_j}\theta=0$), then $\nabla_{Z_j}G=\nabla_{Z_j}|Q|\neq 0$. Otherwise $m=2$ with two contacts $C_1,C_2$, and decomposing $\overline{Q}=\overline{\triangle(P_1,P_2,C_2)}\cup\overline{\triangle(P_1,C_2,C_1)}$ shows that the radial velocity $V_{C_1}=C_1-P_1$ with $V_{C_2}=0$ satisfies $\theta'[V]=0$ and $\left.\frac{\dd}{\dd\varepsilon}\right|_{\varepsilon=0}|Q|=|\triangle(P_1,C_2,C_1)|>0$.

By Lagrange multipliers there is $\mu\in\R$ such that
\begin{equation}\label{eq:Lag}
 \mathcal{L}(Q',T')=\T_\beta(Q',\Gamma)-F(\theta')-\mu\bigl(|Q'|-c_*\theta'\bigr)
 =J_\mu(Q')-F(\theta')+\mu c_*\theta'
\end{equation}
is stationary on $\mathcal{U}$. With $q_*=F'(\theta)-\mu c_*$, stationarity reads
\begin{equation}\label{eq:stationary}
 J_\mu'[V]=q_*\,\theta'[V]\qquad\text{for all }V=(V_{Z_1},\dots,V_{Z_m})\in(\R^2)^m.
\end{equation}
Let $\eta_Z:\partial Q\to[0,1]$ be the piecewise-affine hat function with $\eta_Z=1$ at $Z\in\{Z_1,\dots,Z_m\}$ and $\eta_Z=0$ on $\mathcal{V}(Q)\setminus\{Z\}$. Testing~\eqref{eq:first} and~\eqref{eq:stationary} with $V|_{\partial Q}=\eta_Z V_Z$ (moving $Z$ alone) gives
\begin{equation}\label{eq:hat}
 \nabla_Z J_\mu=\sum_{e\ni Z}\left(\int_e f_e\eta_Z\dd s\right)\nu_e=q_*\nabla_Z\theta.
\end{equation}
The edge normals at $Z$ are linearly independent. Both integrals in~\eqref{eq:hat} vanish whenever $Z\in T$ or $\theta$ is constant (since $\nabla_Z\theta=0$); when $Z=C_i$ in the two-contact case, $\nabla_{C_i}\theta$ lies along the exterior normal of $[P_i,C_i]$ and the integral on the other incident edge vanishes. Thus
\begin{equation}\label{eq:edgevanish}
 \int_e f_e\eta_Z\dd s=0\qquad\text{whenever $e\subset\mathcal{N}$ joins two free corners and $Z\in\partial e$.}
\end{equation}

\smallskip
\noindent\emph{Step 3.}
Evaluate~\eqref{eq:second} on any $V=(V_{Z_1},\dots,V_{Z_m})\in(\R^2)^m$. On an edge $e=(Z_-,Z_+)\subset\mathcal{N}$ joining two free corners, $(V_\nu)_s$ is constant and $V_\tau=(V_{Z_-}\cdot\tau_e)\eta_{Z_-}+(V_{Z_+}\cdot\tau_e)\eta_{Z_+}$, so $\int_e f_e V_\tau(V_\nu)_s\dd s=0$ by~\eqref{eq:edgevanish}. Each edge $e\subset\mathcal{N}$ between $P_i$ and a free corner $Z$ has $V|_e=\eta_Z V_Z$, so
\[
 -2\int_e f_e V_\tau(V_\nu)_s\dd s
 =-2(\partial_s\eta_Z)\left(\int_e f_e\eta_Z\dd s\right)(V_Z\cdot\tau_e)(V_Z\cdot\nu_e).
\]
Each jump $[f_e V_\tau V_\nu]_{\partial e}$ in~\eqref{eq:second} is a linear combination of $(V_{Z_j}\cdot\tau_e)(V_{Z_j}\cdot\nu_e)$ at free corners ($V_{P_1}=V_{P_2}=0$), whose symmetric $2\times 2$ matrix $\frac{1}{2}(\tau_e\otimes\nu_e+\nu_e\otimes\tau_e)$ has trace $\tau_e\cdot\nu_e=0$. Since $\left.\frac{\dd^2}{\dd\varepsilon^2}\right|_{\varepsilon=0}(-F(\theta')+\mu c_*\theta')=-q_*\theta''[V,V]-F''(\theta)(\theta'[V])^2$ along $Z_j+\varepsilon V_{Z_j}$ and $-q_*\theta''$ is likewise block diagonal and trace-free, identity~\eqref{eq:second} becomes
\begin{equation}\label{eq:LagHessian}
 \mathcal{L}''[V,V]=2B_{Q,\Gamma}(\psi,\psi)+\sum_{j=1}^m V_{Z_j}^\top H_j V_{Z_j}-F''(\theta)\bigl(\theta'[V]\bigr)^2,
\end{equation}
with real symmetric matrices $H_1,\dots,H_m\in\R^{2\times 2}$ satisfying $\tr H_j=0$.

Pick a unit eigenvector $E_j\in\R^2$ of $H_j$ for its nonnegative eigenvalue ($j=1,\dots,m$). Since $m\geq 2$, the space $\{V_{Z_j}=\lambda_j E_j : \lambda\in\R^m\}$ meets $\ker DG$ in some nonzero $V$. For this $V$ we have $\sum_{j=1}^m V_{Z_j}^\top H_j V_{Z_j}\geq 0$, $-F''(\theta)(\theta'[V])^2\geq 0$ (Theorem~\ref{thm:concavity}) and $2B_{Q,\Gamma}(\psi,\psi)>0$ (Proposition~\ref{prop:eulerian}), hence $\mathcal{L}''[V,V]>0$. Since $DG\neq 0$, the implicit function theorem gives a $C^2$ curve in $\{G=0\}$ through $(Q,T)$ tangent to $V$, along which $\mathcal{D}=\mathcal{L}$ and $\mathcal{L}'=0$; local maximality would force $\mathcal{L}''[V,V]\leq 0$, a contradiction.
\end{proof}

\subsection{Proof of the comparison}

\begin{proof}[Proof of Theorem~\ref{thm:cap}]
Given a cap $Q_0$ in $T_0$ of apex angle $\theta_0\in(0,\pi)$, fix $c_*=|Q_0|/\theta_0>0$ and $N=\max(4,\#\mathcal{V}(Q_0))$, and maximize $\mathcal{D}(Q,T)$ in~\eqref{eq:Dfunc} over pairs $(Q,T)$ with $\#\mathcal{V}(Q)\leq N$, apex angle $\theta\in(0,\pi)$, and $|Q|=c_*\theta$.

If $M_*=\sup\mathcal{D}>0$, Lemma~\ref{lem:capflux} (with $\mathcal{D}\leq\T_\beta(Q,\Gamma)$) gives $M_*<\infty$ and confines any maximizing sequence $\{(Q_k,T_k)\}$ with $\mathcal{D}(Q_k,T_k)\geq M_*/2>0$ to angles $\theta_k\in[\theta_-,\theta_+]\Subset(0,\pi)$ and side lengths $\ell_{1,k}\leq C$. Since $|Q_k|=c_*\theta_k\geq c_*\theta_->0$, the bounds in~\eqref{eq:capgeom} keep $\ell_{2,k}$ and $L_k$ away from $0$. Modulo rigid motions, the vertices of $T_k$ and the at most $N$ vertices of $Q_k$ (repeated if $\#\mathcal{V}(Q_k)<N$) subconverge to a nondegenerate triangle $T_\infty$ of angle $\theta_\infty\in[\theta_-,\theta_+]$ and base $\Gamma_\infty$ ($|\Gamma_\infty|>0$), and a convex cap $Q_\infty$ in $T_\infty$ with $\#\mathcal{V}(Q_\infty)\leq N$ and $|Q_\infty|=c_*\theta_\infty>0$. Lemma~\ref{lem:continuity} and continuity of $F$ give $\mathcal{D}(Q_\infty,T_\infty)=M_*>0$.

Proposition~\ref{prop:notriangle} gives $Q_\infty=\triangle(P_1,P,P_2)$ for some $P\in\overline{T}_\infty\setminus[P_1,P_2]$. Since $\overline{T}_\infty=\overline{\triangle(P_1,O_\infty,P_2)}$ lies in the closed circumdisk of that triangle and meets its boundary circle away from $[P_1,P_2]$ only at $O_\infty$, the inscribed-angle theorem gives $\gamma:=\angle P_1 P P_2\geq\theta_\infty$, with equality if and only if $P=O_\infty$. Theorem~\ref{thm:triangle} and Corollary~\ref{cor:angle}\textup{(i)} imply
\begin{equation}\label{eq:tricap_chain}
 \T_\beta(Q_\infty,\Gamma_\infty)\leq H_\beta(|Q_\infty|,\gamma)\leq H_\beta(|Q_\infty|,\theta_\infty)=F(\theta_\infty),
\end{equation}
impossible since $\mathcal{D}(Q_\infty,T_\infty)>0$. Thus $\mathcal{D}\leq 0$, and~\eqref{eq:cap} holds at $(Q_0,T_0)$.

If equality holds in~\eqref{eq:cap} at $(Q_0,T_0)$, then $(Q_0,T_0)$ attains $\max\mathcal{D}=0$ for $c_*=|Q_0|/\theta_0$ and $N=\max(4,\#\mathcal{V}(Q_0))$, and $Q_0=\triangle(P_1,P,P_2)$ by Proposition~\ref{prop:notriangle}. Equality in~\eqref{eq:tricap_chain} requires $\gamma=\theta_0$ by Corollary~\ref{cor:angle}\textup{(i)}, hence $P=O$ and $Q_0=T_0$, and Theorem~\ref{thm:triangle} requires $|OP_1|=|OP_2|$. Conversely, $Q_0=T_0=I_{\theta_0,|Q_0|}$ gives equality in~\eqref{eq:cap} by~\eqref{eq:introHF}.
\end{proof}
\section{Proof of the main theorem}\label{sec:global}

\subsection{The area-proportional partition}

Let $\Omega\subset\R^2$ be a simple polygon with $n_0\geq 3$ sides and area $A=|\Omega|>0$. The decomposition of~\cite[Theorem~5 and Section~6]{BBF} splits $\Omega$ into pieces of areas proportional to angles $\theta_j\in(0,\pi)$ summing to $2\pi$, each connected component a convex polygonal cap (Definition~\ref{def:cap}). An earlier covering construction is~\cite[Theorems~2 and~4]{SZ}.

\begin{proposition}\label{prop:partition}
Let $\Omega\subset\R^2$ be a simple polygon with $n_0\geq 3$ sides and area $A>0$. There exist an integer $k\leq n_0$ and $k$ pairs $(Q_j,T_j)$, $j=1,\dots,k$, each $Q_j$ a convex polygonal cap inside a triangle $T_j=\triangle(P_{1,j},O_j,P_{2,j})$ of apex angle $\theta_j\in(0,\pi)$, such that:
\begin{enumerate}[label=\textup{(\roman*)}, leftmargin=2.2em]
\item The open sets $U_j=Q_j\cap\Omega$ have positive area and pairwise disjoint interiors, with $\overline{\Omega}=\bigcup_{j=1}^k\overline{U}_j$.
\item $|U_j|=\dfrac{A\theta_j}{2\pi}$ for $j=1,\dots,k$, and $\displaystyle\sum_{j=1}^k\theta_j=2\pi$.
\item Every connected component $V$ of $U_j$ has $|V|>0$ and forms a convex polygonal cap inside a triangle of apex angle $\theta_j$, with cap base $F_V$ obeying $\overline{F}_V\subseteq\partial V\cap\partial\Omega$.
\end{enumerate}
\end{proposition}

For nonconvex $\Omega$ the components $V\subset U_j$ may have bases $F_V$ that are chords of $Q_j$ distinct from its base; item~\textup{(iii)} covers this case~\cite[Section~6, proof of Theorem~8]{BBF}.

\subsection{The upper bound}

\begin{proof}[Proof of Theorem~\ref{thm:main}, upper bound]
Let $\Omega\subset\R^2$ be a simple polygon with $n_0\leq n$ sides and area $|\Omega|=A$. Proposition~\ref{prop:partition} yields open sets $U_1,\dots,U_k$ with $k\leq n_0\leq n$, $\overline{\Omega}=\bigcup_{j=1}^k\overline{U}_j$, and angles $\theta_1,\dots,\theta_k\in(0,\pi)$ summing to $2\pi$; since each $\theta_j<\pi$, $k\geq 3$.

Set $\Gamma_j=\partial U_j\cap\partial\Omega$ (up to corner points). By Proposition~\ref{prop:partition}\textup{(iii)}, the connected components $V_{j,1},\dots,V_{j,r_j}$ of $U_j$ have positive-length cap bases $F_{j,i}\subseteq\partial V_{j,i}\cap\partial\Omega\subseteq\Gamma_j$. Applying Lemma~\ref{lem:scale}\textup{(i)} to the partition into the connected polygonal cells $V_{j,i}$ and using componentwise additivity, we obtain
\begin{equation}\label{eq:globalrelax}
 \T_\beta(\Omega)\leq\sum_{j=1}^k\sum_{i=1}^{r_j}\T_\beta(V_{j,i},\partial V_{j,i}\cap\partial\Omega)=\sum_{j=1}^k\T_\beta(U_j,\Gamma_j).
\end{equation}
For each $j$, additivity over components, Lemma~\ref{lem:scale}\textup{(ii)} from $\partial V_{j,i}\cap\partial\Omega$ to $F_{j,i}$, and Theorem~\ref{thm:cap} give
\begin{equation}\label{eq:Vrelax}
 \T_\beta(U_j,\Gamma_j)
 =\sum_{i=1}^{r_j}\T_\beta(V_{j,i},\partial V_{j,i}\cap\partial\Omega)
 \leq\sum_{i=1}^{r_j}\T_\beta(V_{j,i},F_{j,i})
 \leq\sum_{i=1}^{r_j}H_\beta(|V_{j,i}|,\theta_j).
\end{equation}
Since $H_\beta(|V_{j,i}|,\theta_j)\leq(|V_{j,i}|/|U_j|)^{3/2}H_\beta(|U_j|,\theta_j)$ by Lemma~\ref{lem:scale}\textup{(iii)} and $\sum_{i=1}^{r_j}(|V_{j,i}|/|U_j|)^{3/2}\leq 1$, with equality only when $r_j=1$, we obtain
\begin{equation}\label{eq:Ubound}
 \T_\beta(U_j,\Gamma_j)\leq H_\beta(|U_j|,\theta_j)=H_\beta\!\left(\frac{A\theta_j}{2\pi},\,\theta_j\right)=F_{\beta,A}(\theta_j).
\end{equation}

Summing~\eqref{eq:Ubound} over $j$ and applying Jensen's inequality to the function $F_{\beta,A}$ (Theorem~\ref{thm:concavity}) at $\frac{1}{k}\sum_{j=1}^k\theta_j=\frac{2\pi}{k}\in(0,\pi)$ gives
\begin{equation}\label{eq:Jensen}
 \T_\beta(\Omega)\leq\sum_{j=1}^k F_{\beta,A}(\theta_j)\leq k F_{\beta,A}\!\left(\frac{2\pi}{k}\right).
\end{equation}
Since $F_{\beta,A}(0)=0$ and $F_{\beta,A}''<0$ on $(0,\pi)$, the slope $t\mapsto F_{\beta,A}(t)/t$ decreases strictly: equality $F_{\beta,A}(t)=(t/s)F_{\beta,A}(s)$ with $0<t<s<\pi$ would make $F_{\beta,A}$ affine on $[0,s]$. Thus $m\mapsto m F_{\beta,A}(2\pi/m)=2\pi\frac{F_{\beta,A}(2\pi/m)}{2\pi/m}$ increases strictly for integers $m\geq 3$, and $3\leq k\leq n$ gives
\begin{equation}\label{eq:globalend}
 \T_\beta(\Omega)\leq n F_{\beta,A}\!\left(\frac{2\pi}{n}\right).
\end{equation}
On $P_{n,A}$ the $n$ radial segments from the center to the vertices cut it into $n$ copies of $I_{2\pi/n,A/n}$. Reflection invariance of $u_{P_{n,A},\beta}$ and uniqueness in Proposition~\ref{prop:wellposed} give $\partial_\nu u_{P_{n,A},\beta}=0$ on every radial segment, and on each sector $u_{P_{n,A},\beta}$ is the mixed solution of $I_{2\pi/n,A/n}$, so $\T_\beta(P_{n,A})=n H_\beta(A/n,2\pi/n)=n F_{\beta,A}(2\pi/n)$. With~\eqref{eq:globalend}, this proves~\eqref{eq:main}.
\end{proof}

\subsection{Equality case}

\begin{proof}[Proof of Theorem~\ref{thm:main}, equality case]
Assume $\T_\beta(\Omega)=\T_\beta(P_{n,A})$. Equality then holds throughout~\eqref{eq:globalrelax}--\eqref{eq:globalend}; strict growth of $m\mapsto m F_{\beta,A}(2\pi/m)$, strict concavity of $F_{\beta,A}$ in~\eqref{eq:Jensen}, and strict superadditivity of $t\mapsto t^{3/2}$ in~\eqref{eq:Ubound} give
\[
 k=n_0=n,\qquad
 \theta_1=\cdots=\theta_n=\frac{2\pi}{n},\qquad
 r_1=\cdots=r_n=1.
\]
Each $U_j$ is connected and attains $\T_\beta(U_j,F_j)=H_\beta(|U_j|,2\pi/n)$, and Theorem~\ref{thm:cap} identifies $U_1,\dots,U_n$ as congruent copies of $I_{2\pi/n,A/n}$ with equal-length bases $F_1,\dots,F_n\subset\partial\Omega$.

No open segment $e'\subset(\partial U_j\cap\partial\Omega)\setminus\overline{F}_j$ can exist. On any such segment $e'$, the primal functional~\eqref{eq:primal} of $(U_j,\partial U_j\cap\partial\Omega)$ lies below that of $(U_j,F_j)$ by at least $\beta\int_{e'}v^2\dd s$ at every trial function $v\in H^1(U_j)$; let $w_j$ be the unique maximizer for $(U_j,\partial U_j\cap\partial\Omega)$. If $\T_\beta(U_j,\partial U_j\cap\partial\Omega)=\T_\beta(U_j,F_j)$, testing the primal functional for $(U_j,F_j)$ at $w_j$ gives $\int_{e'}w_j^2\dd s=0$ and shows that $w_j$ also maximizes this functional. By uniqueness, $w_j$ is the mixed solution of $(U_j,F_j)$, whose trace is strictly positive on the open straight Neumann segment $e'$ by Proposition~\ref{prop:wellposed}, a contradiction.

Denote by $S_1,\dots,S_n$ the $n$ maximal open straight sides of $\Omega$. Because $\overline{\Omega}=\bigcup_{j=1}^n\overline{U}_j$ and each $U_j$ meets $\partial\Omega$ only along $\overline{F}_j$ up to vertices, we have $\partial\Omega=\bigcup_{m=1}^n\overline{S}_m=\bigcup_{j=1}^n\overline{F}_j$, while $F_i\cap F_j=\emptyset$ ($i\neq j$) since $U_i\cap U_j=\emptyset$ on the interior side of $\partial\Omega$. Each open segment $F_j$ contains no corner of $\Omega$ and so lies in $S_{\pi(j)}$ for a map $\pi:\{1,\dots,n\}\to\{1,\dots,n\}$. It is a bijection with $\overline{F}_j=\overline{S}_{\pi(j)}$ for every $j$, because $\bigcup_{j=1}^n\overline{F}_j$ covers $S_1,\dots,S_n$. All $n$ sides of $\Omega$ have length $|F_1|=\cdots=|F_n|$, so $\Omega$ is equilateral.

Every corner of $\Omega$ joins two sides that serve as bases of two adjacent triangles from $\{U_1,\dots,U_n\}$ with disjoint interiors, which bounds each interior angle $\omega_i$ ($i=1,\dots,n$) of $\Omega$ below by $2\cdot\frac{1}{2}\bigl(\pi-\frac{2\pi}{n}\bigr)=\pi-\frac{2\pi}{n}$. Every simple $n$-gon, reflex angles included, has interior angle sum $\sum_{i=1}^n\omega_i=(n-2)\pi=n\bigl(\pi-\frac{2\pi}{n}\bigr)$, so
\[
 \omega_i=\pi-\frac{2\pi}{n}\qquad(i=1,\dots,n).
\]
An equilateral, equiangular $n$-gon with $\omega_i<\pi$ is congruent to $P_{n,A}$.
\end{proof}
\section*{Statement on the use of AI tools}
During the preparation of this manuscript, the authors used ChatGPT (OpenAI) for language and presentation assistance and as an interactive tool for exploratory mathematical discussion. These interactions served to explore and refine possible lines of argument. All mathematical statements, proofs, and computations in the final manuscript were independently verified by the authors, who take full responsibility for the article.

\end{document}